\documentclass[11pt]{amsart}
\usepackage[utf8]{inputenc}
\usepackage[T1]{fontenc}
\usepackage{lmodern,amsmath,amssymb,mathtools,microtype}
\usepackage[a4paper,margin=29mm]{geometry}
\usepackage{graphicx}
\usepackage[mode=image]{standalone}
\usepackage[hidelinks]{hyperref}
\hypersetup{pdftitle={Uniform bounds for Wigner integrals over planar convex sets},pdfauthor={S. Ivan Trapasso},pdfkeywords={Wigner distribution, Weyl quantization, Flandrin conjecture, convexity, oscillatory integrals}}
\makeatletter
\def\@captionfont{\normalfont\small}
\makeatother
\newtheorem{theorem}{Theorem}[section]
\newtheorem{proposition}[theorem]{Proposition}
\newtheorem{lemma}[theorem]{Lemma}
\newtheorem{corollary}[theorem]{Corollary}
\theoremstyle{definition}
\newtheorem{definition}[theorem]{Definition}
\theoremstyle{remark}
\newtheorem{remark}[theorem]{Remark}
\newtheorem*{unremark}{Remark}
\numberwithin{equation}{section}
\newcommand{\R}{\mathbb R}
\newcommand{\one}{\mathbf 1}
\newcommand{\dd}{\,\mathrm{d}}
\newcommand{\e}{\mathrm{e}}
\newcommand{\ii}{\mathrm{i}}
\newcommand{\Op}{\operatorname{Op}^{\mathrm{w}}}
\newcommand{\Pcal}{\mathcal P}
\newcommand{\norm}[1]{\left\lVert #1\right\rVert}
\newcommand{\IE}{\mathcal I_E}
\newcommand{\Acal}{\mathcal A}
\renewcommand{\epsilon}{\varepsilon}

\title[Uniform bounds for Wigner integrals over planar convex sets]{Uniform bounds for Wigner integrals\\ over planar convex sets}
\author{S. Ivan Trapasso}
\address{Dipartimento di Scienze Matematiche ``G. L. Lagrange'', Politecnico di Torino, Corso Duca degli Abruzzi 24, 10129 Torino, Italy}
\email{salvatoreivan.trapasso@polito.it}
\date{}
\begin{document}
	\begin{abstract}
		The weak form of Flandrin's conjecture, as formulated by Lerner, asks whether the integral of the Wigner distribution of a signal over a convex set is controlled by the energy of the signal, uniformly with respect to the set. We prove that this is the case in the phase plane, in a stronger two-sided form: the Weyl quantization of the indicator function of any convex subset of $\R^2$ has operator norm on $L^2(\R)$ bounded by an absolute constant. The proof relies on a multiscale partition of the time axis into cells of appropriate length to account for the effect of the curvature of the boundary, as well as on controlling the interaction between two distant cells.
	\end{abstract}
	\maketitle
	
	\section{Introduction}\label{sec:intro}
	
	Phase space transforms describe a signal simultaneously in time and in frequency, and a quantum state simultaneously in position and in momentum. Among them, the Wigner distribution \cite{Wigner} has become a standard object both in signal analysis and in quantum mechanics; we refer to \cite{Folland,Grochenig,Ville} for extensive background and applications.
	
	Recall that the cross-Wigner distribution of $f,g\in L^2(\R)$ is defined by
	\begin{equation}\label{eq:wigner}
		W(f,g)(z) \coloneqq \int_{\R}\e^{-2\pi\ii y\xi}f(x+y/2)\overline{g(x-y/2)}\dd y,\qquad z=(x,\xi)\in\R^2,
	\end{equation}
	and we simply write $Wf$ in the case where $g=f$. The function $Wf$ is real-valued, and for $f\in\mathcal S(\R)$ its marginals are the energy densities $|f|^2$ and $|\hat f|^2$ in time and in frequency, yielding $\int_{\R^2}Wf(z)\dd z=\norm{f}_{L^2}^2$. It would therefore be tempting to read $Wf$ as an energy density on phase space, and the integral
	\[ \IE (f) \coloneqq \int_E Wf(z) \dd z \]
	as the energy that $f$ places on a phase space region $E\subseteq \R^2$. The uncertainty principle sets the limits of this heuristic view, since for $f\ne0$ the function $Wf$ takes negative values unless $f$ is a generalized Gaussian \cite{Hudson,SotoClaverie}, and the integral of $Wf$ over a region exceeds the total energy of $f$ as soon as its integral over the complement is negative. It is thus natural to wonder how much (signed) mass of its Wigner distribution a normalized signal can place on a given region.
	
	The problem has a precise spectral formulation \cite{BDW}: given a measurable set $E\subset\R^2$, let $\Acal_E \coloneqq \Op(\one_E)$ be the Weyl quantization of its indicator function, which we call the \emph{cutoff} of $E$ since it plays the role of a localization operator on $E$ in phase space; by the very definition of the Weyl quantization (see Section \ref{sec:weyl} below) we have
	\[ \langle \Acal_E f,g\rangle=\int_E W(f,g)(z) \dd z \eqqcolon \IE(f,g), \qquad f,g\in\mathcal S(\R), \]
	where $\IE(f,f)=\IE(f)$. As a result, as long as $\Acal_E$ is bounded (for instance if $|E|<\infty$, see again Section \ref{sec:weyl}), the largest and the smallest signed mass that a normalized signal can place on $E$ (that is, the supremum and the infimum of $\IE(f)$ over $f\in\mathcal S(\R)$ with $\norm{f}_{L^2}=1$) coincide with the spectral edges $\sup\operatorname{spec}\Acal_E$ and $\inf\operatorname{spec}\Acal_E$ respectively.
	
	\textit{Convexity} is the natural geometric constraint in this problem. Indeed, closed convex sets are intersections of half-planes, and if $E$ is a half-plane then $\Acal_E$ is an orthogonal projection (Section \ref{sec:prelim}), so that no signal places more than its whole energy on $E$. Flandrin \cite{Flandrin} conjectured that the same holds for every convex set, namely that $\IE(f) \le\norm{f}_{L^2}^2$ for every convex $E\subset\R^2$. The inequality holds on disks \cite{Flandrin,Lerner}, where a Gaussian is the maximizer; however, Delourme, Duyckaerts and Lerner \cite{DDL} showed that it fails already for squares. In higher dimension, Lieb and Ostrover \cite{LO} proved that the normalized Gaussian is the unique maximizer, up to a constant phase, on the Euclidean balls of $\R^{2d}$ centered at the origin. We refer to the insightful memoir of Lerner \cite{Lerner} for a comprehensive account of the problem.
	
	The question that survives is whether the excess over the total energy is at least bounded, that is, whether $\IE(f)$ is controlled by a multiple of $\norm{f}_{L^2}^2$ that does not depend on $E$. This is the weak form of Flandrin's conjecture, posed as a question in \cite{DDL} and explicitly formulated in \cite[Conjecture 8.4.2]{Lerner}; see also \cite[(10.1)]{BGNO} for its natural analogue in $\R^{2d}$.
	
	\medskip\noindent\textbf{Conjecture}. There is a constant $C>0$ such that, for every convex set $E\subset\R^2$ and every $f\in\mathcal S(\R)$, we have $\IE(f)\le C\norm{f}_{L^2}^2$; in a stronger form, $|\IE(f)|\le C\norm{f}_{L^2}^2$, that is, $\norm{\Acal_E}_{L^2\to L^2}\le C$.
	
	\medskip Lerner proved that the cutoff of a bounded convex polygon with $N\ge3$ sides has norm at most $\sqrt{N/2}$ \cite[Theorem 7.3.2]{Lerner}, and conjectured two bounds for the upper spectral edge, namely a logarithmic bound in $N$ \cite[Conjecture 8.4.1]{Lerner} and a bound uniform over bounded convex sets \cite[Conjecture 8.4.2]{Lerner}. Bennett, Guti\'errez, Nakamura and Oliveira \cite[Theorem 10.1]{BGNO} proved the upper bound up to a factor $C_\eta|E|^\eta$ for every $0<\eta<1/2$; in fact, the duality estimate in \cite[(10.3)]{BGNO} bounds the modulus of the integral as well, with the same loss. They also observed that the conjecture would follow from an $L^2\times L^2\to L^1$ bound for a maximally modulated bilinear Hilbert transform \cite[Remark 10.6]{BGNO}, an operator for which, as noted there, no nontrivial bounds appear to be known. To sum up, the available bounds degenerate as the number of sides or the area of the set grows. This leads to the central question of the present work:
	
	\begin{center}
		\emph{Is the excess bounded uniformly over all convex subsets of the phase plane?}
	\end{center}
	
	We show that the answer is affirmative, even in the stronger two-sided form. In higher dimension the situation is different: a heuristic argument, based on the interference of coherent states, suggests that the answer is negative in $\R^{2d}$ for $d\ge4$; see Section \ref{sec:questions}. This problem will be studied in detail in a forthcoming paper.
	
	\subsection{A uniform bound in the phase plane}
	
	Our main result is the two-sided bound in the following sesquilinear form.
	
	\begin{theorem}\label{thm:plane}
		There is an absolute constant $C_0$ such that, for every convex set $E\subset\R^2$ and all $f,g\in\mathcal S(\R)$,
		\begin{equation}\label{eq:plane}
			\left|\IE(f,g)\right|\le C_0\norm{f}_{L^2}\norm{g}_{L^2}.
		\end{equation}
		Therefore, $\Acal_E$ extends to a bounded self-adjoint operator on $L^2(\R)$ with $-C_0\le \Acal_E\le C_0$.
	\end{theorem}
	
	We emphasize that the constant $C_0$ depends neither on the area of $E$ nor on the number of sides for polygons, and that no additional regularity of $\partial E$ is required. In particular, Theorem \ref{thm:plane} proves \cite[Conjecture 8.4.2]{Lerner}, and it gives the logarithmic bound of \cite[Conjecture 8.4.1]{Lerner} in the stronger form of a bound independent of $N$; it also removes the factor $|E|^\eta$ from \cite[Theorem 10.1]{BGNO} (for sets of small area, however, the bound $\norm{\Acal_E}_{L^2\to L^2}\le|E|^{1/2}$ of Section \ref{sec:weyl} is better). Nevertheless, the proof does not bound the maximally modulated operator of \cite[Remark 10.6]{BGNO}, since the convexity of $E$ is the crucial ingredient used throughout; see Section \ref{sec:questions} for additional comments.
	
	By superposition, the same bound holds for symbols that are more general than indicator functions.
	
	\begin{corollary}\label{cor:weight}
		Let $a$ be a bounded nonnegative measurable function on $\R^2$ whose superlevel sets $\{z\in\R^2:a(z)>s\}$, $s>0$, are convex. Then $\Op(a)$ extends to a bounded operator on $L^2(\R)$, with $\norm{\Op(a)}_{L^2\to L^2}\le C_0\norm{a}_{L^\infty}$.
	\end{corollary}
	
	\begin{proof}
		We have $a=\int_0^{\norm{a}_{L^\infty}}\one_{\{a>s\}}\dd s$ almost everywhere, and since $W(f,g)\in L^1(\R^2)$ for $f,g\in\mathcal S(\R)$, by Fubini's theorem and Theorem \ref{thm:plane} we infer
		\[ |\langle\Op(a)f,g\rangle|\le\int_0^{\norm{a}_{L^\infty}}\Big|\int_{\{a>s\}}W(f,g)(z)\dd z\Big|\dd s\le C_0\norm{a}_{L^\infty}\norm{f}_{L^2}\norm{g}_{L^2}. \qedhere \]
	\end{proof}
	
	Corollary \ref{cor:weight} with $a=\one_E$ gives back Theorem \ref{thm:plane}, showing that the two results are in fact equivalent. Bounds of this type are related to weighted estimates for the Schr\"odinger equation \cite{BGNO}, as we recall in Section \ref{sec:questions}; moreover, the same superposition argument occurs in the proof of \cite[Proposition 10.4]{BGNO}, where it is applied to the superlevel sets of a ray transform.
	
	Although the original problem is naturally formulated on $L^2(\R)$, Theorem \ref{thm:plane} and Corollary \ref{cor:weight} also extend to $L^p(\R)$ for every $1<p<\infty$, with constants depending only on $p$ (Corollary \ref{cor:lp}).
	
	It is worthwhile to briefly illustrate the mechanism behind the proof of Theorem \ref{thm:plane}. The starting point is the observation that, for a compact convex set $E$ with nonempty interior, the integral kernel of $\Acal_E$ at $(x,y)$ depends on $E$ only through its vertical section over the midpoint $m=(x+y)/2$, and the endpoints of these sections describe the graphs of a concave and of a convex function. As a result, Theorem \ref{thm:plane} reduces to a uniform bound for modulated Hilbert transforms on the line with kernel $\e^{2\pi\ii(x-y)\gamma(m)}/(2\pi\ii(x-y))$, where $\gamma$ is convex or concave. We actually prove that the truncations of these operators to $|x-y|>\epsilon$ are bounded on $L^2(\R)$ uniformly with respect to both $\epsilon>0$ and $\gamma$ (Proposition \ref{prop:graph}); this result on singular integrals makes no reference to the Wigner distribution, and it may be of independent interest.
	
	To understand the relevant scale, suppose first that $\gamma$ has constant second derivative $\kappa>0$; the conjugation by a suitable unimodular function then reduces the modulation to a phase of size $\kappa|x-y|^3$, which is bounded at separations below the \emph{cubic scale} $\kappa^{-1/3}$ and produces oscillation above it. In general, however, the curvature may vary arbitrarily along the boundary, hence this scale must be defined locally; we do so by means of a stopping rule that divides the line of the midpoints into cells.
	
	At separations below the length of the cells we are eventually left with a truncated Hilbert transform, while beyond it we need to exploit the oscillation. To this end, the crucial observation is that the interaction between two distant cells decays as the curvature mass between them (i.e., the change of slope of the graph, measured at the scale of the cells) grows, and this is enough to sum all the contributions by almost orthogonality.
	
	\subsection{Related work}
	
	The proof of Proposition \ref{prop:graph} is in the spirit of the theory of oscillatory integral operators, where the decay is governed by the mixed derivative of the phase. In particular, degenerate phases are treated in \cite{PhongSteinMRL,PhongSteinStop,PhongSteinActa} by decomposing the domain into regions adapted to this derivative, also by means of a stopping process, and by summing the corresponding pieces via almost orthogonality. In our case the curvature may vanish on large regions, hence we rely instead on the total curvature accumulated between two cells. 
	
	Phase space cutoffs occur in some neighboring problems: for instance, Derkach and Sobolev \cite{DS} study the eigenvalues of $\Op(\one_\Omega\phi)$ for planar domains $\Omega$ and smooth compactly supported $\phi$, with a sharp bound for polygons and an asymptotic formula for sectors. They describe the decay of the spectrum of one operator, whereas Theorem \ref{thm:plane} concerns its edges, uniformly over all convex sets.
	
	Corollary \ref{cor:weight} compares the operator norm of $\Op(a)$ with the $L^\infty$ norm of the symbol $a$. More general comparisons between the $L^p$ norms of the symbol and the Schatten norms of the operator are known for symbols whose Fourier transform is compactly supported \cite{Liu,LuefSamuelsen,Muller}; the constants depend on the size of the support, and in general this dependence cannot be removed \cite{Liu}. On the other hand, in our context the assumption concerns the geometry of the superlevel sets, no regularity of the symbol is required, and the constant is absolute.
	
	Energy concentration problems in phase space are the subject of a parallel program of the author and collaborators \cite{NRT,SST,SSTBJ,SvelaTrapasso,TrFB}. In particular, for a fixed set $\Omega$ of positive finite measure, the existence of optimizers for the $L^p(\Omega)$ norm was proved in \cite{SST} for the Wigner distribution and all $1\le p<\infty$. If only the area of $\Omega\subset\R^2$ is prescribed and $\int_\Omega Wf(z)\dd z$ is maximized over $\Omega$ and all $f$ with $\norm{f}_{L^2}=1$, then Gaussians fail to be local maximizers for every prescribed area greater than $1/2$, even on strictly convex domains with real analytic boundary \cite{TrFB}. In other words, convexity does not force Gaussians to be optimal, whereas Theorem \ref{thm:plane} shows that it is enough for a uniform bound.
	
	\subsection{Outline}
	
	In Section \ref{sec:prelim} we fix the notation and recall the basic facts on the Weyl quantization. In Section \ref{sec:graph} we deduce Theorem \ref{thm:plane} from a uniform bound for graph operators, and we identify the scale at which the curvature of the graph matters; the uniform bound is proved in Section \ref{sec:plane}, together with its extension to $L^p(\R)$. Finally, Section \ref{sec:questions} collects some comments and open problems.
	
	\section{Preliminaries}\label{sec:prelim}
	
	\subsection{Notation}
	
	We write $X\lesssim Y$ if the inequality $X\le CY$ holds with an absolute constant $C>0$, and $X\asymp Y$ if $X\lesssim Y\lesssim X$. The inner product $\langle f,g\rangle\coloneqq\int_{\R} f(y)\overline{g(y)} \dd y$ on $L^2(\R)$ is linear in the first argument, and extends to the duality pairing between temperate distributions $\mathcal S'(\R)$ and test functions in the Schwartz space $\mathcal S(\R)$. The norm of a bounded operator $T$ on $L^2(\R)$ is denoted by $\norm{T}_{L^2\to L^2}$, and similarly on $L^p(\R)$; we write $X\lesssim_pY$ if the constant may depend on $p$. The Fourier transform is normalized as $\hat f(\xi)\coloneqq\int_{\R}\e^{-2\pi\ii x\xi}f(x)\dd x$. Points of phase space are usually written as $z=(x,\xi)\in\R^2$. We write $|E|$ for the Lebesgue measure of a set $E$; for an interval $I\subset\R$ and $a>0$, $aI$ denotes the open interval concentric with $I$ of length $a|I|$.
	
	\subsection{The Wigner distribution and the Weyl quantization}\label{sec:weyl}
	
	For $f,g\in\mathcal S(\R)$ the cross-Wigner distribution \eqref{eq:wigner} belongs to $\mathcal S(\R^2)$ and satisfies $W(g,f)=\overline{W(f,g)}$; in particular, $Wf$ is real-valued. Moreover, Moyal's identity $\langle W(f_1,g_1),W(f_2,g_2)\rangle=\langle f_1,f_2\rangle\overline{\langle g_1,g_2\rangle}$ holds for $f_1,f_2,g_1,g_2\in L^2(\R)$; see \cite[Chapter 4]{Grochenig} for further details.
	
	Given a bounded measurable function $a$ on $\R^2$, the Weyl quantization $\Op(a)$ is the operator from $\mathcal S(\R)$ to $\mathcal S'(\R)$ defined by
	\[ \langle\Op(a)f,g\rangle\coloneqq\langle a,W(g,f)\rangle=\int_{\R^2}a(z)W(f,g)(z)\dd z,\qquad f,g\in\mathcal S(\R). \]
	If $a$ is real-valued then $\Op(a)$ is symmetric, and if $a\in L^2(\R^2)$ then Moyal's identity shows that $\Op(a)$ extends to a Hilbert-Schmidt operator on $L^2(\R)$ with Hilbert-Schmidt norm $\norm{a}_{L^2}$. In particular, we have $\norm{\Acal_E}_{L^2\to L^2}\le|E|^{1/2}$ for every set $E$ of finite measure.
	
	It is well known that the Weyl quantization intertwines the affine symplectic maps of phase space, namely the area- and orientation-preserving affine maps of the plane, with unitary operators on $L^2(\R)$ \cite[Chapters 2 and 4]{Folland}. More precisely, for $z_0=(x_0,\xi_0)\in\R^2$ define the associated time-frequency shift by $\pi(z_0)f(t)\coloneqq\e^{2\pi\ii\xi_0t}f(t-x_0)$; then we have $\pi(z_0)^*\Op(a)\pi(z_0)=\Op(a(\cdot+z_0))$, and for every $S\in\mathrm{Sp}(2,\R)=\mathrm{SL}(2,\R)$ there is a unitary operator $\mathcal U(S)$ on $L^2(\R)$ (a metaplectic operator), unique up to a constant phase factor, such that
	\[ \mathcal U(S)^*\Op(a)\mathcal U(S)=\Op(a\circ S). \]
	Multiplication by the chirp $\e^{\pi\ii\kappa x^2}$, with $\kappa\in\R$, is the metaplectic operator associated with the symplectic shear $(x,\xi)\mapsto(x,\xi+\kappa x)$.
	
	Finally, consider a half-plane $E=\{z\in\R^2:\omega\cdot(z-z_0)>0\}$ with $\omega=(\omega_1,\omega_2)\ne0$; then $z\in E$ if and only if $S(z-z_0)\in\{\xi>0\}$, where
	\[ S\coloneqq\begin{pmatrix}\omega_2/|\omega|^2 & -\omega_1/|\omega|^2\\ \omega_1 & \omega_2\end{pmatrix}\in\mathrm{Sp}(2,\R), \]
	and the previous identities give
	\[ \Acal_E=V^*\Op(\one_{\{\xi>0\}})V,\qquad V\coloneqq\mathcal U(S)\pi(-z_0). \]
	Since $\Op(\one_{\{\xi>0\}})$ is the Fourier multiplier with symbol $\one_{(0,\infty)}(\xi)$, which is an orthogonal projection, and $V$ is unitary, $\Acal_E$ is an orthogonal projection as well.
	
	\section{Graph operators}\label{sec:graph}
	
	A crucial ingredient of our argument is that, in the phase plane, the frequency integral in the kernel of a cutoff can be computed explicitly; as a result, the cutoff of a convex set reduces to two singular integral operators on the line, one for each of the two graphs that bound the set.
	
	\subsection{From half-planes to graph operators}\label{sec:graphop}
	
	At least formally, $\Op(a)$ is the integral operator with kernel (see \cite[Chapter 2]{Folland})
	\[ K_a(x,y)=\int_\R a\Big(\frac{x+y}2,\xi\Big)\e^{2\pi\ii(x-y)\xi}\dd\xi. \]
	Notably, the kernel at $(x,y)$ depends only on the values of the symbol on the vertical line over the midpoint $m\coloneqq(x+y)/2$. We refer to the line over which $m$ ranges as the \emph{midpoint line}.
	
	Let us first examine the simplest instance of a convex set, namely the half-plane $\{\xi<c\}$ with fixed $c\in\R$. The corresponding cutoff is the Fourier multiplier with symbol $\one_{(-\infty,c)}(\xi)=\frac12-\frac12\operatorname{sgn}(\xi-c)$ for $\xi\ne c$. Recall that the Hilbert transform $\mathsf Hf(x)\coloneqq\pi^{-1}\operatorname{p.v.}\int_\R\frac{f(y)}{x-y}\dd y$ has symbol $-\ii\operatorname{sgn}(\xi)$ \cite[Section 5.1]{GrafakosCFA}, and set $M_cf(x)\coloneqq\e^{2\pi\ii cx}f(x)$. Since $\widehat{M_cf}(\xi)=\hat f(\xi-c)$, the operator $M_c\mathsf HM_{-c}$ is the Fourier multiplier with symbol $-\ii\operatorname{sgn}(\xi-c)$, hence $-\frac12\operatorname{sgn}(\xi-c)$ is the symbol of $\frac1{2\ii}M_c\mathsf HM_{-c}$ and we have
	\[ \Op(\one_{\{\xi<c\}})=\frac12I+\frac1{2\ii}M_c\mathsf HM_{-c}. \]
	The kernel of $\mathsf H$ is $1/(\pi(x-y))$, and the conjugation by $M_c$ multiplies it by $\e^{2\pi\ii cx}\e^{-2\pi\ii cy}$. As a result, away from the diagonal the kernel of $\Op(\one_{\{\xi<c\}})$ is $\e^{2\pi\ii(x-y)c}/(2\pi\ii(x-y))$, that is, a Hilbert kernel modulated at the frequency $c$.
	
	Consider now the case where the half-plane is replaced by the region below a graph; the constant level $c$ becomes a function of the midpoint, and this motivates introducing the following family of operators.
	
	\begin{definition}[Graph operators]\label{def:graph}
		Given a measurable function $\gamma\colon\R\to\R$, let
		\[ S_\gamma\coloneqq\{(u,\xi)\in\R^2:\xi<\gamma(u)\} \]
		be the region below its graph. The \emph{graph operator} associated with $\gamma$ is
		\[ T_\gamma\coloneqq\Op(\one_{S_\gamma})-\frac12I. \]
	\end{definition}
	
	A priori $T_\gamma$ is just a continuous operator from $\mathcal S(\R)$ to $\mathcal S'(\R)$; the next result shows that it coincides with a Hilbert transform modulated by the value of $\gamma$ at the midpoint.
	
	\begin{proposition}[Kernel of a graph operator]\label{prop:subgraph}
		For $\epsilon>0$ let $T_\gamma^\epsilon$ be the operator with kernel
		\begin{equation}\label{eq:T}
			K(x,y)=\one_{\{|x-y|>\epsilon\}}\frac{\e^{2\pi\ii(x-y)\gamma(m)}}{2\pi\ii(x-y)},\qquad m=\frac{x+y}{2}.
		\end{equation}
		Then $\langle T_\gamma f,g\rangle=\lim_{\epsilon\downarrow0}\langle T_\gamma^\epsilon f,g\rangle$ for all $f,g\in\mathcal S(\R)$.
	\end{proposition}
	
	\begin{proof}
		Recall that the sine integral $\operatorname{Si}(u)\coloneqq\int_0^u\frac{\sin s}s\dd s$ is bounded on $[0,\infty)$ and converges to $\frac\pi2$ as $u\to+\infty$. For $0<\epsilon<H<\infty$ let $k_{\epsilon,H}(t)\coloneqq\one_{\{\epsilon<|t|<H\}}(2\pi\ii t)^{-1}$ be the truncated Hilbert kernel. Combining the contributions of $t$ and $-t$, and then substituting $s=2\pi|a|t$ for $a\ne0$, we see that
		\begin{align*}
			\widehat{k_{\epsilon,H}}(a)&=\int_\epsilon^H\frac{\e^{-2\pi\ii at}-\e^{2\pi\ii at}}{2\pi\ii t}\dd t=-\frac1\pi\int_\epsilon^H\frac{\sin(2\pi at)}t\dd t\\
			&=-\frac{\operatorname{sgn}(a)}\pi\big(\operatorname{Si}(2\pi|a|H)-\operatorname{Si}(2\pi|a|\epsilon)\big),
		\end{align*}
		which is bounded uniformly in $a,\epsilon,H$ and converges to $-\frac12\operatorname{sgn}(a)$ for every $a\in\R$ as $H\uparrow\infty$ and $\epsilon\downarrow0$, in any order.
		
		Now set $m=(x+y)/2$ and $t=x-y$, that is, $x=m+t/2$ and $y=m-t/2$. We see that in \eqref{eq:wigner} the function $\xi\mapsto W(f,g)(m,\xi)$ for fixed $m$ coincides with the Fourier transform of $s\mapsto f(m+s/2)\overline{g(m-s/2)}$; by Fourier inversion at $s=-t$ we thus have
		\[ f(y)\overline{g(x)}=f(m-t/2)\overline{g(m+t/2)}=\int_\R\e^{-2\pi\ii t\xi}W(f,g)(m,\xi)\dd\xi. \]
		We multiply by $k_{\epsilon,H}(t)\e^{2\pi\ii t\gamma(m)}$ and integrate in $t$ and $m$: by Fubini's theorem (which applies because $k_{\epsilon,H}\in L^1(\R)$ and $W(f,g)\in L^1(\R^2)$) we obtain
		\begin{align*}
			\int_\R\int_\R k_{\epsilon,H}(t)\e^{2\pi\ii t\gamma(m)}&f(m-t/2)\overline{g(m+t/2)}\dd t\dd m\\
			&=\int_\R\int_\R\widehat{k_{\epsilon,H}}(\xi-\gamma(m))W(f,g)(m,\xi)\dd\xi\dd m.
		\end{align*}
		The left-hand side converges to $\langle T_\gamma^\epsilon f,g\rangle$ as $H\uparrow\infty$ by dominated convergence, and letting $\epsilon\downarrow0$ we obtain, again by dominated convergence,
		\[ \lim_{\epsilon\downarrow0}\langle T_\gamma^\epsilon f,g\rangle=\int_\R\int_\R\Big(\one_{\{\xi<\gamma(m)\}}-\frac12\Big)W(f,g)(m,\xi)\dd\xi\dd m, \]
		which is exactly $\langle T_\gamma f,g\rangle$ because $\int_\R W(f,g)(m,\xi)\dd\xi=f(m)\overline{g(m)}$.
	\end{proof}
	
	Let us also note that the kernel \eqref{eq:T} at $(y,x)$ is the complex conjugate of the kernel at $(x,y)$, hence $T_\gamma^\epsilon$ is formally self-adjoint; conjugating the kernel for $\gamma$ gives the negative of the kernel for $-\gamma$, so that $T_\gamma^\epsilon$ and $T_{-\gamma}^\epsilon$ have the same norm. Since $|K(x,y)|=\one_{\{|x-y|>\epsilon\}}\frac1{2\pi|x-y|}$, no bound for $T_\gamma$ can be obtained without exploiting cancellation.
	
	\begin{remark}[Polynomial graphs]\label{rem:related}
		When $\gamma$ is a polynomial of degree at most $k$, the phase $(x-y)\gamma((x+y)/2)$ is a real polynomial in $(x,y)$ of degree at most $k+1$, and the theorem of Ricci and Stein on oscillatory singular integrals \cite{RicciStein} bounds $T_\gamma$ on $L^2(\R)$ with a constant depending only on $k$. If $\gamma$ is convex or concave, then Proposition \ref{prop:graph} below provides an absolute constant instead. For further details on the relation between graph operators and the maximally modulated bilinear Hilbert transform of \cite[Remark 10.6]{BGNO} we refer to Section \ref{sec:questions}.
	\end{remark}
	
	\subsection{Convex sets as strips between two graphs}\label{sec:strip}
	
\begin{figure}[htbp]
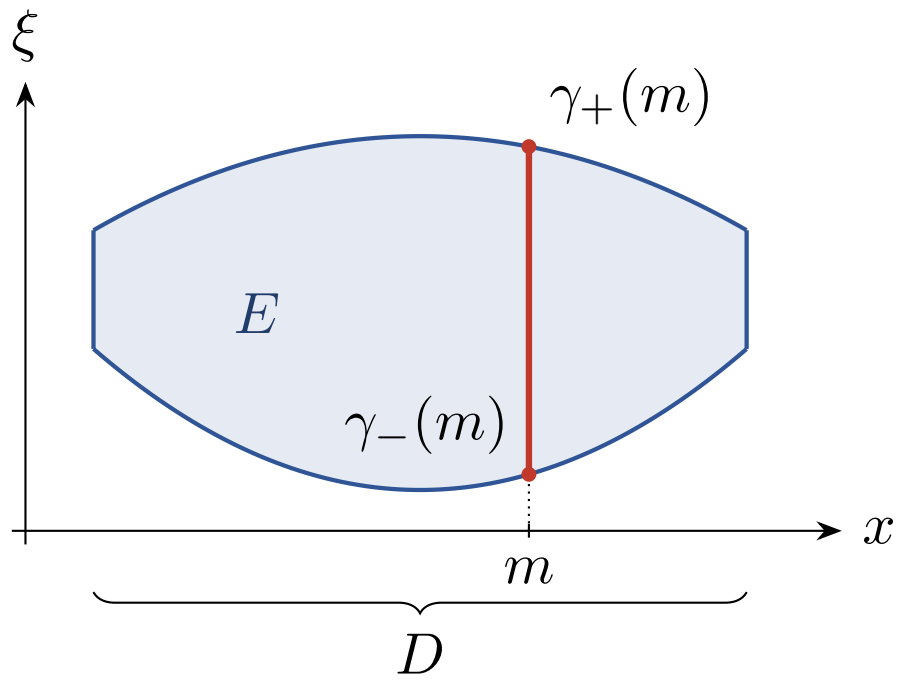

		\centering
		\includestandalone{figures/fig1a_strip}
		\caption{\label{fig:strip}A compact convex set $E$ as the region between the graphs of a convex function $\gamma_-$ and of a concave function $\gamma_+$, with its vertical section over a midpoint $m$ (red).}
	\end{figure}

	Let $E$ be a compact convex set with nonempty interior, and let $D$ be the interior of the projection of $E$ on the first axis. For $u\in D$ the vertical section of $E$ over $u$ is a compact interval $[\gamma_-(u),\gamma_+(u)]$, and the convexity of $E$ implies that $\gamma_-$ is convex and $\gamma_+$ is concave \cite[Theorem 5.3]{Rockafellar}; in other words, $E$ is the region between the two graphs, up to a null set (Figure \ref{fig:strip}).
	
	The kernel of $\Acal_E$ can then be computed directly: for almost every $(x,y)$ we have $x\ne y$ and $m\notin\partial D$, hence $\one_E(m,\xi)=\one_D(m)\one_{[\gamma_-(m),\gamma_+(m)]}(\xi)$ (all the expressions containing $\one_D(m)$ are understood to vanish if $m\notin D$) and
	\begin{align*}
		K_{\one_E}(x,y)&=\int_\R\one_E(m,\xi)\e^{2\pi\ii(x-y)\xi}\dd\xi=\one_D(m)\int_{\gamma_-(m)}^{\gamma_+(m)}\e^{2\pi\ii(x-y)\xi}\dd\xi\\
		&=\one_D(m)\bigg[\frac{\e^{2\pi\ii(x-y)\xi}}{2\pi\ii(x-y)}\bigg]_{\xi=\gamma_-(m)}^{\xi=\gamma_+(m)}=\one_D(m)\frac{\e^{2\pi\ii(x-y)\gamma_+(m)}-\e^{2\pi\ii(x-y)\gamma_-(m)}}{2\pi\ii(x-y)}.
	\end{align*}
	Up to the factor $\one_D(m)$, this is the difference of two kernels of the form \eqref{eq:T}; each of them is singular on the diagonal, while the difference is bounded by the vertical diameter of $E$. Nonetheless, graph operators involve functions defined on the whole line, whereas $\gamma_\pm$ are only defined on $D$, and in general they do not extend to finite concave and convex functions on $\R$ (for instance, if $E$ is a disk then their slopes are unbounded near the endpoints of $D$). We then approximate $\gamma_\pm$ by concave and convex functions on $\R$ with slopes $\pm k$ to the left of $D$ and $\mp k$ to the right of $D$, and let $k\to +\infty$. In the following result we show that over the points $m\notin\overline D$ these approximations of $\gamma_+$ and $\gamma_-$ tend to $-\infty$ and $+\infty$ respectively, hence the difference of the indicator functions of the regions below the two graphs tends to $-1$; in the limit, this only produces the multiplication operator by $-\one_{\R\setminus D}$, which is bounded.
	
	\begin{lemma}[Strip formula]\label{lem:strip}
		Let $E$, $D$ and $\gamma_\pm$ be as above. There are convex functions $\gamma_-^k\colon\R\to\R$ and concave functions $\gamma_+^k\colon\R\to\R$, $k\ge1$, such that, for all $f,g\in\mathcal S(\R)$,
		\[ \IE(f,g)=\lim_{k\to\infty}\big(\langle T_{\gamma_+^k}f,g\rangle-\langle T_{\gamma_-^k}f,g\rangle\big)+\int_{\R\setminus D}f(m)\overline{g(m)}\dd m. \]
	\end{lemma}
	
	\begin{proof}
		The functions $\gamma_\pm$ are bounded, and we approximate them by means of
		\[ \gamma_-^k(u)\coloneqq\inf_{v\in D}\big(\gamma_-(v)+k|u-v|\big),\qquad\gamma_+^k(u)\coloneqq\sup_{v\in D}\big(\gamma_+(v)-k|u-v|\big),\qquad u\in\R, \]
		which are convex and concave respectively; indeed, $\gamma_-^k$ is the infimal convolution of two convex functions, and so is $-\gamma_+^k$. For $u\in D$ we get $\gamma_-^k(u)=\gamma_-(u)$ as soon as $k$ exceeds the modulus of the slope of a supporting line to $\gamma_-$ at $u$, and similarly for $\gamma_+$; if $u\notin\overline D$ we have instead $\gamma_\pm^k(u)\to\mp\infty$. As a result, for almost every $(m,\xi)$ and $k$ large enough (depending on $(m,\xi)$) we have the following: if $m\in D$, then $\gamma_\pm^k(m)=\gamma_\pm(m)$ and $\one_{\{\xi<\gamma_+^k(m)\}}-\one_{\{\xi<\gamma_-^k(m)\}}=\one_E(m,\xi)$; if $m\notin\overline D$, then $\gamma_+^k(m)<\xi<\gamma_-^k(m)$ and the same difference equals $0-1=-1$. The terms $\frac12I$ in the definition of $T_{\gamma_\pm^k}$ cancel out, and dominated convergence against $W(f,g)\in\mathcal S(\R^2)$ finally gives
		\[ \lim_{k\to\infty}\big(\langle T_{\gamma_+^k}f,g\rangle-\langle T_{\gamma_-^k}f,g\rangle\big)=\IE(f,g)-\int_{\R\setminus D}\int_\R W(f,g)(m,\xi)\dd\xi\dd m, \]
		where the last inner integral equals $f(m)\overline{g(m)}$.
	\end{proof}
	
	Lemma \ref{lem:strip} therefore expresses the cutoff of $E$ in terms of graph operators associated with convex and concave functions; Theorem \ref{thm:plane} is then a consequence of the following uniform bound, which is the main technical result of the paper and will be proved in Section \ref{sec:plane}.
	
	\begin{proposition}[Uniform bound for graph operators]\label{prop:graph}
		There is an absolute constant $C_1>0$ such that, for every convex or concave function $\gamma\colon\R\to\R$, we have $\norm{T_\gamma^\epsilon}_{L^2\to L^2}\le C_1$ for all $\epsilon>0$. In particular, $\norm{T_\gamma}_{L^2\to L^2}\le C_1$.
	\end{proposition}
	
	\begin{proof}[Proof of Theorem \ref{thm:plane}, assuming Proposition \ref{prop:graph}]
		First, let $E$ be a compact convex set with nonempty interior, and let $\gamma_\pm^k$ be the functions provided by Lemma \ref{lem:strip}. In light of Proposition \ref{prop:graph} the operators $T_{\gamma_+^k}$ and $T_{\gamma_-^k}$ have norm at most $C_1$ for every $k$, hence
		\begin{align*}
			|\IE(f,g)|&\le\limsup_{k\to\infty}\big(|\langle T_{\gamma_+^k}f,g\rangle|+|\langle T_{\gamma_-^k}f,g\rangle|\big)+\int_{\R\setminus D}|f(m)||g(m)|\dd m\\
			&\le(2C_1+1)\norm{f}_{L^2}\norm{g}_{L^2},
		\end{align*}
		which is \eqref{eq:plane} with $C_0=2C_1+1$.
		
		Let us now treat a general convex set $E$ with nonempty interior by means of an approximation argument. Indeed, in this case the sets $\overline E\cap[-k,k]^2$ are compact and convex, they have nonempty interior for $k$ large, and they exhaust $\overline E$. Since the boundary of a convex set is a null set and $W(f,g)\in\mathcal S(\R^2)$, dominated convergence gives \eqref{eq:plane} for $E$ with the same constant. If $E$ has empty interior, then it lies in a line and $\IE(f,g)=0$.
		
		Finally, $\Acal_E$ extends by density to a bounded operator on $L^2(\R)$, which is self-adjoint because the symbol $\one_E$ is real; moreover, \eqref{eq:plane} with $g=f$ gives $-C_0\le\Acal_E\le C_0$.
	\end{proof}
	
	\begin{unremark}[The converse implication]
		It is worth highlighting that Theorem \ref{thm:plane} and Proposition \ref{prop:graph} are actually equivalent. Indeed, either $S_\gamma$ or its complement is convex, hence Theorem \ref{thm:plane} gives $\norm{T_\gamma}_{L^2\to L^2}\le C_0+1/2$. To recover the truncations we use a regularization by Schur multipliers as in \cite{LT}: take $\chi\in C_c^\infty(\R)$ with $0\le\chi\le1$, equal to one on $[-1,1]$ and supported in $[-2,2]$; then Fourier inversion implies that the operator
		\[ \widetilde T_\gamma^\epsilon\coloneqq T_\gamma-\int_\R\widehat\chi(s)M_{s/\epsilon}T_\gamma M_{-s/\epsilon}\dd s \]
		satisfies
		\[ K_{\widetilde T_\gamma^\epsilon}(x,y)=\Big(1-\chi\Big(\frac{x-y}\epsilon\Big)\Big)K_{T_\gamma}(x,y),\qquad\norm{\widetilde T_\gamma^\epsilon}_{L^2\to L^2}\le\big(1+\norm{\widehat\chi}_{L^1}\big)\norm{T_\gamma}_{L^2\to L^2}, \]
		where $K_T$ denotes the distribution kernel of $T$ and the integral is understood in the weak operator sense. The localization properties of $1-\chi$, Proposition \ref{prop:subgraph} and Schur's test finally give
		\[ \norm{T_\gamma^\epsilon-\widetilde T_\gamma^\epsilon}_{L^2\to L^2}\le\int_{\{\epsilon<|t|<2\epsilon\}}\frac1{2\pi|t|}\dd t=\frac{\log2}\pi. \]
	\end{unremark}
	
	\begin{unremark}[A logarithmic bound]
		The size of the kernel of $\Acal_E$ alone is not enough to prove Theorem \ref{thm:plane}, since it only gives a bound with a logarithmic loss in the area. To be precise, let $E$, $D$ and $\gamma_\pm$ be as in Lemma \ref{lem:strip}, and set $L\coloneqq|D|$ and $B\coloneqq\sup_D(\gamma_+-\gamma_-)$. At fixed $x$ the kernel vanishes unless $y$ belongs to an interval of length $2L$, and its modulus is at most $\min\{B,(\pi|x-y|)^{-1}\}$, a nonincreasing function of $|x-y|$. Schur's test then gives
		\[ \norm{\Acal_E}_{L^2\to L^2}\le2\int_0^L\min\Big\{B,\frac1{\pi t}\Big\}\dd t\lesssim\log(2+LB)\lesssim\log(2+|E|), \]
		since $LB\le2|E|$ by concavity. The loss is genuine: if $E=[-L/2,L/2]\times[-B/2,B/2]$ and $LB\ge2$, testing against $\one_{[-L/2,L/2]}$ shows that the operator with kernel $|K_{\one_E}|$ has norm $\gtrsim\log(LB)$. A uniform bound must therefore exploit the cancellation in the kernel, already for rectangles.
	\end{unremark}
	
	It remains to prove Proposition \ref{prop:graph}; to this end, we first need to identify the scale at which the curvature of the graph comes into play.
	
	\subsection{The cubic scale}\label{sec:cubic}
	
	As already observed, no bound for $T_\gamma$ can be obtained without exploiting cancellation. There are two possible sources: the odd symmetry of the Hilbert kernel, as in the case of half-planes, and the oscillation due to the modulation. In order to understand which of them prevails at a given separation $|x-y|$, we first remove the modulation from the kernel \eqref{eq:T}, up to a phase error $\delta(x,y)$; we then express this error in terms of the curvature of the graph, and finally we determine the scale at which it becomes of order one.
	
	\medskip\noindent\emph{Removing the modulation.} A phase of the form $F(x)-F(y)$ with real-valued $F$ is harmless: the factor $\e^{2\pi\ii(F(x)-F(y))}$ in the kernel of an operator amounts indeed to the conjugation by the multiplication by $\e^{2\pi\ii F}$, which is unitary. Let then $\gamma\colon\R\to\R$ be a continuous function with primitive $F$; the phase in \eqref{eq:T} is almost of this form, since $(x-y)\gamma(m)$ is the approximation of the integral $\int_y^x\gamma(u)\dd u=F(x)-F(y)$ provided by the midpoint rule. In particular, if we denote the corresponding error by
	\[ \delta(x,y)\coloneqq\int_y^x\big(\gamma(u)-\gamma(m)\big)\dd u=F(x)-F(y)-(x-y)\gamma(m), \]
	the kernel \eqref{eq:T} factorizes as
	\[ K(x,y)=\e^{2\pi\ii F(x)}\bigg(\one_{\{|x-y|>\epsilon\}}\frac{\e^{-2\pi\ii\delta(x,y)}}{2\pi\ii(x-y)}\bigg)\e^{-2\pi\ii F(y)}. \]
	As a result, $T_\gamma^\epsilon$ is unitarily equivalent to the operator $\e^{-2\pi\ii F}T_\gamma^\epsilon\e^{2\pi\ii F}$, whose kernel is
	\begin{equation}\label{eq:normal}
		\one_{\{|x-y|>\epsilon\}}\frac{\e^{-2\pi\ii\delta(x,y)}}{2\pi\ii(x-y)}.
	\end{equation}
	This is just a perturbation of the truncated Hilbert kernel as long as $\delta$ is small, whereas for convex graphs we shall exploit oscillation at large separations. The two regimes require different arguments, hence for every midpoint $m$ we need to identify the \emph{critical separation}, namely the value of $|x-y|$ at which $\delta$ becomes of order one. The distinction between the phases $(x-y)\gamma(m)$ and $F(x)-F(y)$ surfaces as well in the magnetic Weyl calculus \cite{MP}; for the cubic bound on their difference $\delta$ when $\gamma$ has bounded second derivative, see \cite{NVS}.
	
	\medskip\noindent\emph{The error in terms of the curvature.} Let us consider now the case where $\gamma$ is convex, and introduce the curvature\footnote{Note that here and below by curvature we conveniently mean the second derivative of $\gamma$ rather than the Euclidean curvature of its graph.} measure $\mu\coloneqq\gamma''$, the second derivative being taken in the sense of distributions: for a smooth graph we have $\mathrm d\mu(u)=\gamma''(u)\dd u$, while each vertex of a polygonal graph contributes an atom whose mass is the jump of the slope. In particular, $\mu(I)$ accounts for the change of slope of the graph over an interval $I$, and the error $\delta$ is a weighted integral of the curvature: to be precise, we have $\delta(y,x)=-\delta(x,y)$ and
	\begin{equation}\label{eq:midpoint}
		\delta(x,y)=\frac12\int_{[y,x]}\min\{a-y,x-a\}^2\dd\mu(a),\qquad y<x.
	\end{equation}
	This is the Peano kernel formula for the midpoint rule (see for instance \cite{TW} for smooth functions), written here in terms of the measure $\mu$; we recall the short proof for completeness. Let $\gamma'_+$ be the right derivative of $\gamma$; since $\gamma'_+(s)=\gamma'_+(y)+\mu((y,s])$ for $s\ge y$, integrating in $s\in[y,u]$ and using Fubini's theorem we obtain
	\[ \gamma(u)=\gamma(y)+\gamma'_+(y)(u-y)+\int_{(y,x]}(u-a)_+\dd\mu(a),\qquad u\in[y,x]. \]
	In other words, on $[y,x]$ the function $\gamma$ is the sum of an affine function and of a superposition of the functions $u\mapsto(u-a)_+$ weighted by the curvature. The error $\delta(x,y)$ depends linearly on $\gamma$ and vanishes for affine functions, hence it is enough to compute it for a single vertex $a\in[y,x]$:
	\[ \int_y^x(u-a)_+\dd u-(x-y)(m-a)_+=\frac{(x-a)^2}2-(x-y)(m-a)_+=\frac12\min\{a-y,x-a\}^2, \]
	as one sees by distinguishing the cases $a\ge m$ and $a<m$. Integrating with respect to $\mu$ gives \eqref{eq:midpoint}; moreover, since the weight $\min\{a-y,x-a\}^2$ is at most $|x-y|^2/4$, for every interval $I$ containing $x$ and $y$ we obtain
	\begin{equation}\label{eq:tangent}
		|\delta(x,y)|\le\frac{|x-y|^2}8\mu(I).
	\end{equation}
	The constant $1/8$ is actually sharp, since equality holds if $\mu$ is an atom at the midpoint $m$; see also \cite[Corollary 3]{Dragomir}, where the bound is given in terms of $\gamma'_-(x)-\gamma'_+(y)=\mu((y,x))$ for $y<x$. Note in addition that $\min\{a-y,x-a\}=\frac{x-y}2-|m-a|$, showing that for a fixed midpoint $m$ the error $\delta(x,y)$ is a nondecreasing function of the separation $x-y>0$ by \eqref{eq:midpoint}; the transition between the two regimes thus occurs only once.
	
	\medskip\noindent\emph{Three model cases.} It is instructive to examine the size of $\delta$ in the simplest situations, where the critical separation is respectively infinite, constant, and dependent on the midpoint.
	\begin{enumerate}
		\item If $\gamma(u)=\kappa u+c$ is affine, then $\mu=0$ and $\delta=0$, hence there is no finite critical separation. In this case $T_\gamma$ is unitarily equivalent to $\frac1{2\ii}\mathsf H$, the graph operator of $\gamma=0$ (Section \ref{sec:graphop}), whose symbol is $-\frac12\operatorname{sgn}(\xi)$; in particular, $\norm{T_\gamma}_{L^2\to L^2}=\frac12$. This is consistent with the covariance properties of Section \ref{sec:weyl}, since the affine symplectic map $(x,\xi)\mapsto(x,\xi+\kappa x+c)$ takes the half-plane $\{\xi<0\}$ to the region below the graph of $\gamma$.
		\item If $\gamma(u)=\kappa u^2/2$ with $\kappa>0$, then $\mathrm d\mu(a)=\kappa\dd a$ and by symmetry around $m$ we have
		\[ \delta(x,y)=\frac\kappa2\cdot2\int_0^{(x-y)/2}s^2\dd s=\frac{\kappa(x-y)^3}{24}. \]
		As a result, $\delta=O(1)$ as long as $|x-y|$ does not exceed the \emph{cubic scale} $\kappa^{-1/3}$, up to a constant, while $\delta$ becomes large well beyond this scale (which is the same for every midpoint). For the region above the parabola $\gamma(u)=u^2$, the reduction to a convolution operator with cubic phase already appears in \cite[Lemma 4.2.1]{Lerner}.
		\item If $\gamma(u)=\alpha(u-a)_+$ with $\alpha>0$ (i.e., if the graph has a single vertex at $a$ with slope jump $\alpha$), then $\mu$ is an atom of mass $\alpha$ at $a$. For $y<x$ we thus have
		\[ \delta(x,y)=\frac\alpha2\min\{a-y,x-a\}^2=\frac\alpha2\Big(\frac{x-y}2-|m-a|\Big)^2 \]
		if $a\in[y,x]$, and $\delta(x,y)=0$ otherwise. At the vertex ($m=a$) the error is of order one at the scale $\alpha^{-1/2}$, while for a general midpoint the interval $[y,x]$ must first reach the vertex, and the critical separation becomes of order $\alpha^{-1/2}+|m-a|$.
	\end{enumerate}
	
	\medskip\noindent\emph{The general case.} The third case shows that the critical separation depends in general on the midpoint, hence the scale at which we split the kernel must be defined locally along the midpoint line. The bound \eqref{eq:tangent} suggests the quantity to look at: we have $\delta(x,y)=O(1)$ for all $x,y\in I$ as soon as $|I|^2\mu(I)=O(1)$. This quantity equals $\kappa|I|^3$ in the second case and $\alpha|I|^2$ in the third one, provided that $a\in I$, in accordance with the scales found above. The local counterpart of the cubic scale at a given point is then governed by how far we can enlarge an interval $I$ about the point while keeping $|I|^2\mu(I)\le1$. We determine this scale in Section \ref{sec:partition} by means of a stopping rule.
	
	\section{Proof of the uniform bound for graph operators}\label{sec:plane}
	
	In this section we provide a proof of Proposition \ref{prop:graph}. Let us begin with some convenient reductions:
	\begin{itemize}
		\item By the symmetry $\gamma\mapsto-\gamma$ recorded in Section \ref{sec:graphop}, it suffices to treat convex $\gamma$.
		\item Moreover, we may assume that $\gamma$ is smooth: if $\gamma_k$ is the convolution of $\gamma$ with a nonnegative smooth mollifier supported in $[-1/k,1/k]$, then $\gamma_k$ is smooth and convex, and $\gamma_k\to\gamma$ pointwise; therefore, for every fixed $\epsilon>0$, the kernels of $T_{\gamma_k}^\epsilon$ converge pointwise to that of $T_\gamma^\epsilon$ and are bounded in modulus by $(2\pi\epsilon)^{-1}$. By dominated convergence $\langle T_{\gamma_k}^\epsilon f,g\rangle\to\langle T_\gamma^\epsilon f,g\rangle$ for all $f,g\in\mathcal S(\R)$, implying that a uniform bound for $T_{\gamma_k}^\epsilon$ passes to the limit.
		\item We also assume that $\gamma''$ does not vanish identically: in the affine case $\delta=0$ in \eqref{eq:normal}, and the claim follows from the uniform bound on the multipliers $\widehat{k_{\epsilon,H}}$ in the proof of Proposition \ref{prop:subgraph}.
	\end{itemize}
	
	In the rest of this section $\mu$ is then the measure with smooth density $\gamma''$. All implicit constants are absolute; in particular, they do not depend on $\gamma$.
	
	\medskip\noindent\emph{Proof roadmap.} First, we divide the midpoint line into cells, whose length plays the role of the local cubic scale (Section \ref{sec:partition}); then we split $T_\gamma^\epsilon$ according to whether the separation $|x-y|$ is smaller or larger than the length of the cell that contains the midpoint $m$. In the first case the phase $\delta$ in \eqref{eq:normal} is bounded and can be removed up to a harmless error, and we are eventually left with a truncated Hilbert transform (Section \ref{sec:split}). In the second case we exploit the oscillation by means of a $TT^*$ argument: the curvature between two cells makes the corresponding kernels oscillate against each other (Section \ref{sec:gap}), and the interactions are summed by means of Schur's test and of the Cotlar-Stein lemma (Section \ref{sec:summation}).
	
	\subsection{The stopping partition at the cubic scale}\label{sec:partition}
	
	As anticipated in Section \ref{sec:cubic}, the local cubic scale is determined by the tradeoff between the length of an interval $I$ and the condition $|I|^2\mu(I)\le1$; note that the left-hand side may jump past one when $I$ reaches a vertex if $\gamma$ is not smooth. This quantity, already appearing in \eqref{eq:tangent}, is natural also because it is invariant under the dilations $(x,\xi)\mapsto(\lambda x,\xi/\lambda)$, $\lambda>0$, which conjugate $T_\gamma$ to $T_{\gamma_\lambda}$, with $\gamma_\lambda(u)\coloneqq\lambda^{-1}\gamma(u/\lambda)$, through the unitary operator $U_\lambda f(x)\coloneqq\lambda^{-1/2}f(x/\lambda)$. We then select the maximal dyadic intervals on which it is at most one, with $\mu(3I)$ in place of $\mu(I)$. In this way each interval also takes into account the curvature immediately outside it; otherwise, a very long interval without curvature could be adjacent to a very short one containing a vertex. As we will see in Lemma \ref{lem:cells}, this ensures that neighboring intervals have comparable lengths. Similar partitions of convex curves based on the product of the length of an interval and the variation of the slope on it already appeared in \cite{Cladek,SZ}; here the midpoint error accounts for the additional factor $|I|$ in the stopping rule.
	
	\begin{definition}\label{def:partition}
		The \emph{stopping partition} $\Pcal$ is the family of the maximal half-open dyadic intervals $I=[j2^{-n},(j+1)2^{-n})$, $j,n\in\mathbb Z$, such that
		\begin{equation}\label{eq:stopping}
			|I|^2\mu(3I)\le1.
		\end{equation}
		Its elements are referred to as \emph{cells}.
	\end{definition}
	
	\begin{figure}[htbp]
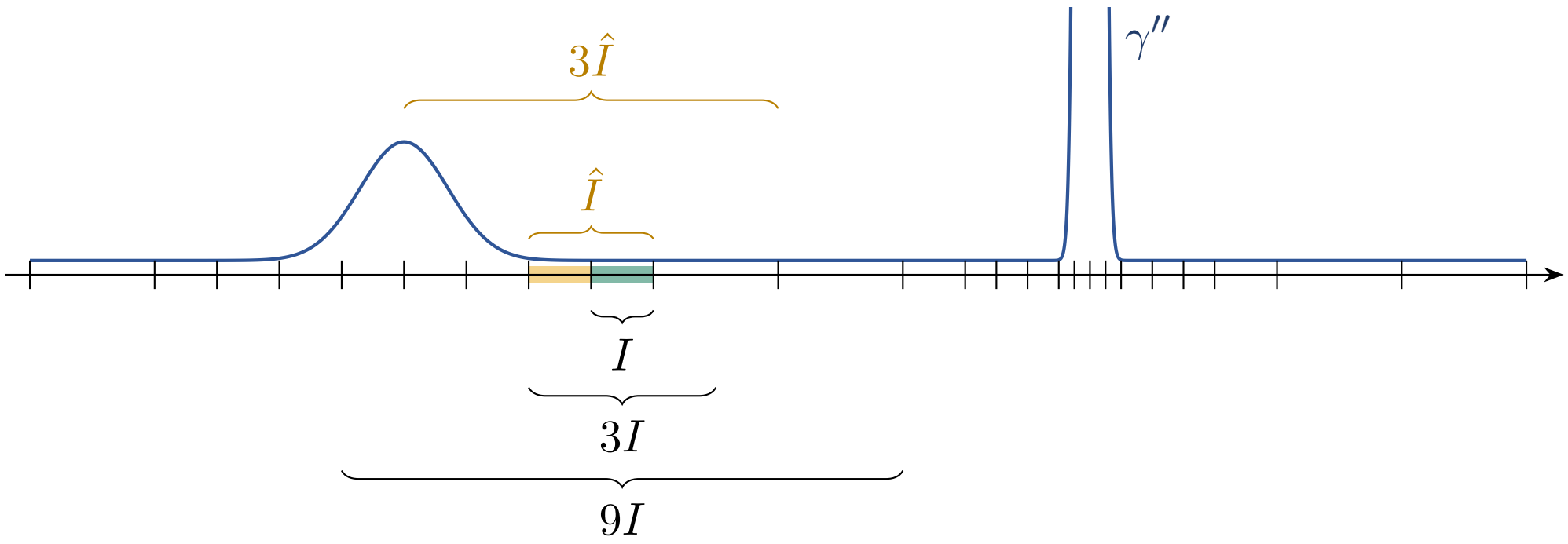

		\centering
		\includestandalone{figures/fig_partition}
		\caption{\label{fig:partition}The stopping partition (ticks) for a schematic curvature density $\gamma''$ (blue) with a smooth bump and a sharp peak (truncated). The cell $I$ (green) satisfies $|I|^2\mu(3I)\le1$, whereas its dyadic parent $\hat I$ does not, because $3\hat I$ reaches the bump; since $3\hat I\subset9I$, this bounds $\mu(9I)$ from below (Lemma \ref{lem:cells}(1)).}
	\end{figure}
	
	Let us stress that the triples $3I$ of all sufficiently short dyadic intervals $I$ meeting a given bounded set lie in a common bounded interval, and since $\mu$ is finite on bounded sets condition \eqref{eq:stopping} holds for all such $I$ of sufficiently small length; on the other hand, it fails for the long ones because $3I$ eventually contains a fixed interval of positive mass. The maximal intervals thus exist and $\Pcal$ is indeed a partition of the line; moreover, by maximality the lengths of the cells that meet a given bounded set are bounded from below, hence there are finitely many such cells.
	
	The next result records the three properties of the cells used below: the curvature near a cell is significant precisely at the scale of its length; neighboring cells have comparable lengths; the curvature mass between two cells is large compared with $t^{-2}$ if there are many cells of length $t$ between them. For a related estimate on the separation of directions of boxes of comparable lengths along a convex curve, see \cite[Lemma 2.21]{Roy}. Here, by the \emph{gap} between two cells we mean the open interval between them, and a cell is said to lie in a gap if its interior does. It is worth emphasizing that a cell $I$ need not carry any curvature itself (for instance, along an affine portion of the graph), and the lower bound in (1) concerns indeed its neighborhood $9I$. Moreover, the specific constants are just chosen for convenience but they ultimately play no role: the interval $3I$ is the union of $I$ and of its two dyadic neighbors of the same length, up to endpoints, while $9I$ contains the interval $3\hat I$ corresponding to the dyadic parent $\hat I$ of $I$.
	
	\begin{lemma}[Cells]\label{lem:cells}
		The stopping partition $\Pcal$ enjoys the following properties.
		\begin{enumerate}
			\item If $I\in\Pcal$ has length $s$ then $\mu(3I)\le s^{-2}$ and $\mu(9I)>(4s^2)^{-1}$.
			\item If $I,J\in\Pcal$ have lengths $s,t$ and $2I\cap2J\ne\varnothing$, then $s/16<t<16s$.
			\item If the gap $G$ between two cells contains $k$ cells of length $t$, then $1+t^2\mu(G)\ge(k+1)/36$.
		\end{enumerate}
	\end{lemma}
	
	\begin{proof}
		The first bound in (1) is precisely the stopping rule, whereas the dyadic parent $\hat I$ of $I$ has length $2s$ and violates it by the maximality of $I$, namely $(2s)^2\mu(3\hat I)>1$. If $c$ denotes the center of $I$, that of $\hat I$ is $c\pm s/2$ and thus $3\hat I$ has length $6s$ and is contained in $(c-7s/2,c+7s/2)\subset9I$ (Figure \ref{fig:partition}). As a consequence, we have $\mu(9I)\ge\mu(3\hat I)>(2s)^{-2}$.
		
		Concerning (2), suppose by contradiction that $t\le s/16$; the center of $J$ then lies within distance $s+t$ of that of $I$, hence $9J\subset3I$ and (1) gives $(4t^2)^{-1}<\mu(9J)\le\mu(3I)\le s^{-2}$, which is inconsistent with the assumption. The other bound follows by symmetry.
		
		The claim (3) is trivial if $k\le8$, while for $k>8$ we first discard the four leftmost and the four rightmost cells of length $t$ in $G$; each of the remaining $k-8$ cells $J$ satisfies $9J\subset G$, hence $\mu(9J)>(4t^2)^{-1}$ by (1), and each point belongs to at most nine of the intervals $9J$. Summing over $J$ then gives $9\mu(G)\ge(k-8)/(4t^2)$, and thus $1+t^2\mu(G)\ge(k+28)/36$.
	\end{proof}
	
	As a consequence, the length of a cell coincides with the critical separation of Section \ref{sec:cubic}, up to absolute constants. To be precise, for $m\in\R$ and $h>0$ set $\delta_m(h)\coloneqq\delta(m+h/2,m-h/2)$, namely the error at the midpoint $m$ and at the separation $h$. By \eqref{eq:midpoint} we have
	\[ \delta_m(h)=\frac12\int_\R\Big(\frac h2-|a-m|\Big)_+^2\dd\mu(a), \]
	which is a continuous and nondecreasing function of $h$, strictly increasing where it is positive, and tends to $+\infty$ as $h\to+\infty$ because $\mu\ne0$. There is therefore a unique $h_*(m)>0$ such that $\delta_m(h_*(m))=1$, and if $m$ belongs to a cell $I$ of length $s$ then
	\[ s<h_*(m)<16s. \]
	Indeed, \eqref{eq:tangent} and Lemma \ref{lem:cells}(1) give $\delta_m(s)\le s^2\mu(3I)/8\le1/8$; at the same time we have $|a-m|\le5s$ for every $a\in9I$, and again by Lemma \ref{lem:cells}(1) we obtain $\delta_m(16s)\ge(8s-5s)^2\mu(9I)/2>9/8$.
	
	We also see that the critical separation itself varies continuously along the midpoint line: if $d=|m-m'|$ then the triangle inequality gives
	\[ \frac{h+2d}2-|a-m'|\ge\frac h2-|a-m|, \quad a\in\R, \]
	hence $\delta_{m'}(h+2d)\ge\delta_m(h)$; choosing $h=h_*(m)$ and exchanging $m$ and $m'$ thus gives
	\[ |h_*(m)-h_*(m')|\le2|m-m'|. \]
	
	\begin{remark}[Affine arclength]\label{rem:affine}
		Each cell carries affine arclength at most one, since by H\"older's inequality
		\[ \int_I\gamma''(u)^{1/3}\dd u\le|I|^{2/3}\mu(I)^{1/3}\le\big(|I|^2\mu(3I)\big)^{1/3}\le1. \]
		The stopping partition can thus be viewed as a discrete, measure-theoretic counterpart of a decomposition of a convex curve into arcs of bounded affine arclength; the affine arclength measure, being invariant under area-preserving affine maps, is the natural normalization behind uniform Fourier restriction estimates for convex curves \cite{Fraccaroli,Oberlin}. A classical discrete description of affine length (due to Blaschke) in terms of the areas of suitable triangles can be found in \cite{LM}. Nonetheless, Definition \ref{def:partition} makes sense for every nonzero curvature measure and the stopping partition also detects the curvature concentrated at the vertices, unlike affine arclength (which vanishes on polygons).
	\end{remark}
	
	\subsection{Splitting according to the separation}\label{sec:split}
	
	Let $s(m)$ denote the length of the cell containing a given $m\in\R$; we split the kernel $K$ of $T_\gamma^\epsilon$ in \eqref{eq:T} according to whether the separation $|x-y|$ is smaller or larger than $s(m)$, and the second part further into dyadic ranges of separation.
	
	To be more precise, let $T_0$ be the operator whose kernel $K_0$ is the restriction of $K$ to $|x-y|<s(m)$. Moreover, for $N=2^n$ with $n\ge0$ and a cell $I$ of length $s$, let $V_I$ be the operator with kernel
	\begin{equation}\label{eq:VI}
		V_I(x,y)\coloneqq\one_I(m)\,\one_{[Ns,2Ns)\cap(\epsilon,\infty)}(x-y)\,\frac{\e^{2\pi\ii(x-y)\gamma(m)}}{2\pi\ii(x-y)}.
	\end{equation}
	For the sake of readability we omit the dependence of $T_0$ and $V_I$ on $\epsilon$, and that of $V_I$ on $N$. Since the part of $K$ with $y-x\ge s(m)$ is the adjoint of the one with $x-y\ge s(m)$, for all $x,y\in\R$ we have
	\begin{equation}\label{eq:split}
		K(x,y)=K_0(x,y)+\sum_{N=2^n,\,n\ge0}\,\sum_{I\in\Pcal}\Big(V_I(x,y)+\overline{V_I(y,x)}\Big),
	\end{equation}
	where at most one of the terms on the right-hand side does not vanish.
	
	It is then enough to bound the pieces separately: for $N$ fixed, let $T_N^+$ denote the sum of the operators $V_I$ over an arbitrary finite family of cells (we restrict to finite families in order to avoid any issue of convergence). Proposition \ref{prop:graph} then follows from the bounds
	\[ \norm{T_0}_{L^2\to L^2}\lesssim1,\qquad\norm{T_N^+}_{L^2\to L^2}\lesssim N^{-\theta}\quad\text{for some absolute constant }\theta>0, \]
	provided that they are uniform with respect to $\epsilon$ and to the family of cells. Indeed, let $f,g\in C_c^\infty(\R)$ be supported in a bounded interval $A$, so that only the midpoints $m\in A$ and the separations $|x-y|\le|A|$ are involved in the computation of $\langle T_\gamma^\epsilon f,g\rangle$. The first condition selects finitely many cells, namely those that meet $A$; the second one then selects finitely many values of $N$, since $Ns\le|x-y|\le|A|$ and the lengths $s$ of these cells are bounded from below. By \eqref{eq:split} and the previous bounds, summing over $N=2^n$ we obtain
	\[ |\langle T_\gamma^\epsilon f,g\rangle|\lesssim\Big(1+2\sum_{n\ge0}2^{-n\theta}\Big)\norm{f}_{L^2}\norm{g}_{L^2}\lesssim\norm{f}_{L^2}\norm{g}_{L^2}, \]
	uniformly in $\epsilon$. Since $K$ is bounded for fixed $\epsilon$, this extends to $f,g\in\mathcal S(\R)$ by approximation in $L^1$ and in $L^2$, and hence to $L^2(\R)$ by density, so that $\norm{T_\gamma^\epsilon}_{L^2\to L^2}\lesssim1$; the bound for $T_\gamma$ follows by letting $\epsilon\downarrow0$ in Proposition \ref{prop:subgraph}.
	
	Let us first deal with $T_0$, which eventually reduces to a bound for the Hilbert transform; the bound for $T_N^+$ is the subject of Sections \ref{sec:gap} and \ref{sec:summation}. For $f\in L^p(\R)$, $1<p<\infty$, consider the maximal truncated Hilbert transform and the Hardy-Littlewood maximal function:
	\[ \mathsf H_*f(x)\coloneqq\sup_{\epsilon>0}\frac1\pi\bigg|\int_{\{|x-y|>\epsilon\}}\frac{f(y)}{x-y}\dd y\bigg|,\qquad\mathcal Mf(x)\coloneqq\sup_{r>0}\frac1{2r}\int_{x-r}^{x+r}|f(y)|\dd y. \]
	Both operators are bounded on $L^p(\R)$, see \cite[Theorems 5.1.12 and 2.1.6]{GrafakosCFA}.
	
	\begin{lemma}[Short separations]\label{lem:short}
		Set $\widetilde T_0\coloneqq\e^{-2\pi\ii F}T_0\e^{2\pi\ii F}$, where $F$ is a primitive of $\gamma$. For every $1<p<\infty$, $f\in L^p(\R)$ and $x\in\R$ we have
		\[ \sup_{\epsilon>0}|\widetilde T_0f(x)|\lesssim\mathsf H_*f(x)+\mathcal Mf(x). \]
		In particular, $\norm{T_0}_{L^p\to L^p}\lesssim_p1$ uniformly in $\epsilon>0$, hence $\norm{T_0}_{L^2\to L^2}\lesssim1$.
	\end{lemma}
	
	\begin{proof}
		The kernel of $\widetilde T_0$ is the restriction of \eqref{eq:normal} to $|x-y|<s(m)$. We compare it with the Hilbert kernel restricted to $\epsilon<|x-y|<s(x)$, where the threshold $s(x)$ no longer depends on $y$.
		
		Let us first replace $s(m)$ by $s(x)$: if $|x-y|<s(m)$ or $|x-y|<s(x)$ then the doubles of the cells containing $x$ and $m$ intersect, and Lemma \ref{lem:cells}(2) guarantees $s(x)/16<s(m)<16s(x)$. The two restrictions can thus differ only if $s(x)/16\le|x-y|<16s(x)$, where the Hilbert kernel is $O(1/s(x))$. Concerning the phase, if $|x-y|<s(m)$ then by \eqref{eq:tangent} and Lemma \ref{lem:cells}(1) its removal costs at most
		\[ \frac{|\delta(x,y)|}{|x-y|}\le\frac{|x-y|}{8s(m)^2}\le\frac1{8s(m)}\lesssim\frac1{s(x)}. \]
		To sum up, we have
		\[ \bigg|\one_{\{\epsilon<|x-y|<s(m)\}}\frac{\e^{-2\pi\ii\delta(x,y)}}{2\pi\ii(x-y)}-\frac{\one_{\{\epsilon<|x-y|<s(x)\}}}{2\pi\ii(x-y)}\bigg|\lesssim\frac{\one_{\{|x-y|<16s(x)\}}}{s(x)}. \]
		After multiplying the right-hand side by $|f(y)|$ and integrating in $y$ we get
		\[ \frac1{s(x)}\int_{\{|x-y|<16s(x)\}}|f(y)|\dd y\lesssim\mathcal Mf(x). \]
		The second kernel in the previous bound vanishes if $\epsilon\ge s(x)$, while for $\epsilon<s(x)$ we have
		\[ \int_{\{\epsilon<|x-y|<s(x)\}}\frac{f(y)}{2\pi\ii(x-y)}\dd y=\frac1{2\ii}\bigg(\frac1\pi\int_{\{|x-y|>\epsilon\}}\frac{f(y)}{x-y}\dd y-\frac1\pi\int_{\{|x-y|>s(x)\}}\frac{f(y)}{x-y}\dd y\bigg). \]
		Both terms in brackets are at most $\mathsf H_*f(x)$ in modulus, hence the claimed pointwise bound follows. The bounds for $\mathsf H_*$ and $\mathcal M$ give the claim on the norms, since $|\widetilde T_0(\e^{-2\pi\ii F}f)|=|T_0f|$.
	\end{proof}
	
	\subsection{Curvature in the gap controls the interaction of distant cells}\label{sec:gap}
	
	We are now left with the long separations; let us first explain why cancellation is necessary.
	
	\begin{remark}[Cancellation is necessary]\label{rem:entropy}
		In the regime of long separations we are forced to exploit the oscillation of the kernel between distinct cells, since a naive route involving its modulus alone would not suffice. Consider indeed $\gamma(u)\coloneqq u^2/6$; since $|I|^2\mu(3I)=|I|^3$, the cells are the intervals $[j,j+1)$, $j\in\mathbb Z$. For $\epsilon<1$ and every $N=2^n$, the modulus of the kernel of $\sum_{I\in\Pcal}V_I$ is then $\one_{[N,2N)}(x-y)/(2\pi(x-y))$. The convolution with a nonnegative function has norm on $L^2(\R)$ equal to the integral of the function, which is $\frac{\log2}{2\pi}$ in this case and thus does not decay in $N$. Since these integrals add up over $N$, the modulus of the kernel of $T_\gamma^\epsilon-T_0$ is not integrable in $x-y$ and does not define a bounded operator on $L^2(\R)$; if we restrict to $x,y\in(-L,L)$, then the norm grows like $\log L$, namely logarithmically in the area of the region between the graph of $\gamma$ and the line $\xi=\gamma(L)$.
	\end{remark}
	
	The following bound is the missing piece in the proof of the main result.
	
	\begin{proposition}[Decay in the separation]\label{prop:decay}
		For every $N=2^n$ with $n\ge0$ we have
		\[ \norm{T_N^+}_{L^2\to L^2}\lesssim N^{-1/16}. \]
	\end{proposition}
	
	The value of the exponent here plays no role, and we have not tried to optimize it: any negative power of $N$ is summable over $N=2^n$, $n\ge0$, and together with Lemma \ref{lem:short} this proves Proposition \ref{prop:graph}.
	
	\begin{figure}[htbp]
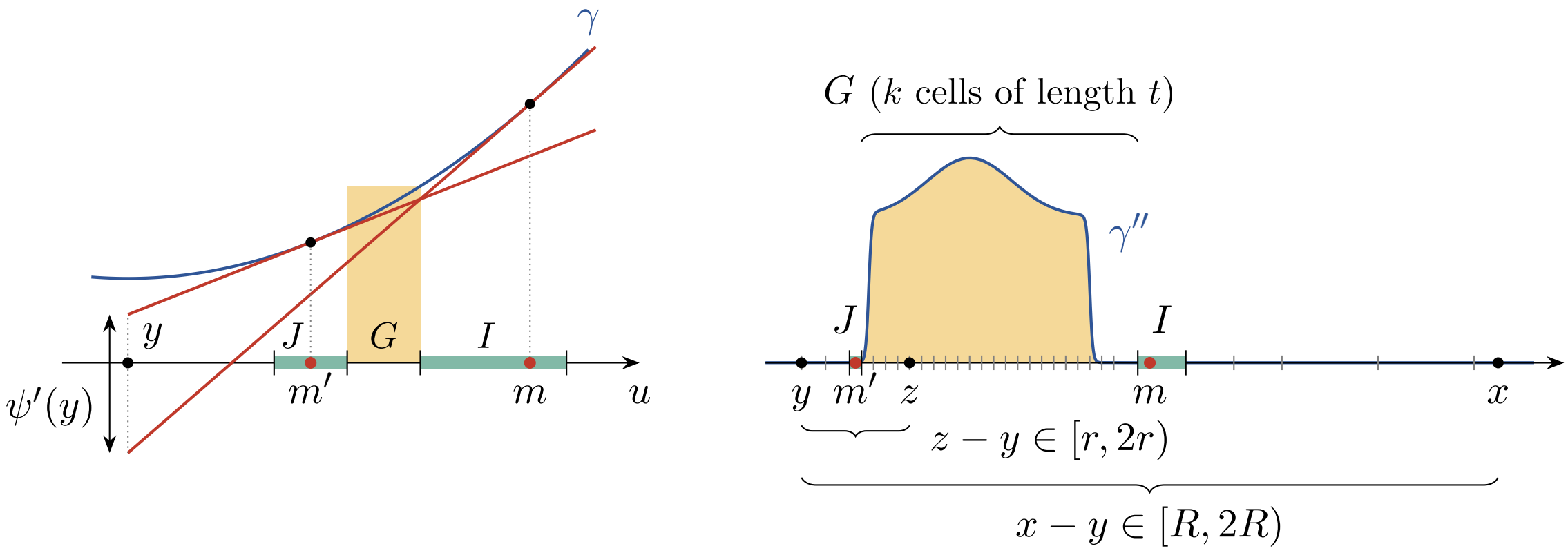

		\centering
		\includestandalone{figures/fig_pair}
		\caption{\label{fig:pair}The geometry of Lemma \ref{lem:pair}. Left: $\psi'(y)$ is the difference of the heights at $y$ of the tangent lines (red) at $m'$ and at $m$. Right: a similar configuration, where $R=Ns$ and $r=Nt$; the ticks are the stopping partition of $\gamma''$ (blue), and $\mu(G)$ is the orange area. By \eqref{eq:identity} we have $|\psi'(y)|\ge r\mu(G)/2$.}
	\end{figure}
	
	Before proving Proposition \ref{prop:decay} (at the end of Section \ref{sec:summation}), let us discuss the overall strategy. Since the modulus of the kernel alone gives no decay in $N$ (cf.\ Remark \ref{rem:entropy}), we exploit the oscillation by means of a standard $TT^*$ argument, in the spirit of the operator versions of the van der Corput lemma \cite{PhongSteinMRL}. The kernel of $T_N^+(T_N^+)^*$ at $(x,z)$ is the sum over all pairs of cells $I,J$ of the integrals
	\begin{equation}\label{eq:KIJ}
		K_{IJ}(x,z)\coloneqq\int_\R V_I(x,y)\overline{V_J(z,y)}\dd y,
	\end{equation}
	where the midpoints $m=(x+y)/2$ and $m'=(z+y)/2$ belong to $I$ and $J$ respectively. For fixed $x$ and $z$ the phase of the integrand is $2\pi\psi(y)$, with $\psi(y)\coloneqq(x-y)\gamma(m)-(z-y)\gamma(m')$, and we expect cancellation if $\psi$ varies rapidly.
	
	The crucial point is that $\psi'$ is determined by the curvature between the two midpoints. Indeed, since $(x-y)/2=m-y$ we have
	\[ -\partial_y\big((x-y)\gamma(m)\big)=\gamma(m)-(m-y)\gamma'(m)\eqqcolon\tau_y(m), \]
	namely the height at $y$ of the tangent line to the graph at $m$. The same holds for $z$ and $m'$, so that $\psi'(y)=\tau_y(m')-\tau_y(m)$ is a difference of heights (Figure \ref{fig:pair}, left). Differentiating with respect to the point of tangency $a$ shows that the terms containing $\gamma'(a)$ cancel out and $\tau_y'(a)=-(a-y)\gamma''(a)$; in other words, as $a$ increases the height at $y$ decreases at a rate given by the curvature at $a$ weighted by the distance $a-y$. Integrating between $m'$ and $m$ we thus obtain
	\begin{equation}\label{eq:identity}
		\psi'(y)=\int_{m'}^m(a-y)\gamma''(a)\dd a.
	\end{equation}
	Note that the curvature enters with a positive weight as in \eqref{eq:midpoint}. In particular, if $G$ denotes the gap between $I$ and $J$ and $t$ is the shorter of their lengths, then both midpoints lie at least $Nt/2$ to the right of $y$ and the interval between them contains $G$, hence $|\psi'|\ge Nt\mu(G)/2$. As a result, $\psi$ varies by an amount of order at least $Nt^2\mu(G)$ if $y$ ranges over an interval of length comparable with $t$, which is the largest possible one. In general this does not ensure cancellation, since $\psi'$ need not be monotone; nevertheless, the contribution of the gap to $\psi'$ is an affine function of $y$, and that of the two cells can be treated as an error.
	
	Controlling only the size of the kernels yields a bound $O((N^2s)^{-1})$ for the integral $K_{IJ}(x,z)$ in \eqref{eq:KIJ}, where $s$ is the longer of the two lengths: the two factors in the integrand are indeed $O((Ns)^{-1})$ and $O((Nt)^{-1})$, and $y$ ranges over an interval of length at most $2t$. In Lemma \ref{lem:pair} we show that, due to the oscillation, this bound improves by a factor $(1+t^2\mu(G))^{-1}$. In particular, the interaction between $I$ and $J$ becomes weaker as the number of cells of length $t$ between them grows: if the gap $G$ contains $k$ cells of length $t$, then this factor is at most $36/(k+1)$ by Lemma \ref{lem:cells}(3).
	
	\begin{lemma}[Pair estimate]\label{lem:pair}
		Let $I,J\in\Pcal$ have lengths $s\ge t$, let $G$ be the gap between them (with $G=\varnothing$ if $I=J$), and set $R\coloneqq Ns$, $r\coloneqq Nt$. The kernel $K_{IJ}$ of $V_IV_J^*$ satisfies
		\begin{equation}\label{eq:pair}
			|K_{IJ}(x,z)|\lesssim\frac1{N^2s}\cdot\frac1{1+t^2\mu(G)}.
		\end{equation}
		Moreover, $K_{IJ}$ vanishes unless $x\in I+[R/2,R]$, $z\in J+[r/2,r]$ and $(x-z)/2\in I-J$; in particular, $V_IV_J^*=0$ unless $J$ lies within distance $R$ of $I$.
	\end{lemma}
	
	\begin{proof}
		With the notation introduced above, by \eqref{eq:KIJ} and \eqref{eq:VI} we have
		\[ K_{IJ}(x,z)=\frac1{4\pi^2}\int_Y\e^{2\pi\ii\psi(y)}\phi(y)\dd y,\qquad\phi(y)\coloneqq\frac1{(x-y)(z-y)}, \]
		where $Y$ denotes the set of $y$ such that $m\in I$, $m'\in J$, $x-y\in[R,2R)$ and $z-y\in[r,2r)$, with both separations larger than $\epsilon$. The support claims follow from $x=m+(x-y)/2$, $z=m'+(z-y)/2$ and $(x-z)/2=m-m'$, together with $x-z=(x-y)-(z-y)\in(R-2r,2R-r)$, which gives $|m-m'|<R$ because $r\le R$. Moreover, each of the conditions defining $Y$ confines $y$ to an interval, hence $Y$ is an interval of length $|Y|\le2t$ because $y=2m'-z$ with $m'\in J$. Finally, note that on $Y$ the amplitude $\phi$ is positive, increasing and bounded by $(Rr)^{-1}$.
		
		\medskip\noindent\emph{Splitting the phase derivative.} For $y\in Y$ let $L_y$ be the interval between the two midpoints; let then $\sigma\in\{-1,1\}$ be the ($y$-independent) sign of $x-z=2(m-m')$, with the agreement that $\sigma=1$ if $x=z$. With these symbols at our disposal, \eqref{eq:identity} can be recast as $\sigma\psi'(y)=\int_{L_y}(a-y)\dd\mu(a)$, where $a-y\ge r/2$ because both midpoints lie at least $r/2$ to the right of $y$. Furthermore, up to endpoints we have $G\subset L_y\subset I\cup G\cup J$, hence we can isolate the contribution of the gap:
		\[ \sigma\psi'(y)=\int_G(a-y)\dd\mu(a)+\rho(y),\qquad\rho(y)\coloneqq\int_{L_y\setminus G}(a-y)\dd\mu(a). \]
		The first term is an affine function of $y$; the second one is less regular since $L_y$ depends on $y$, but its size is controlled by the stopping rule. More precisely, we have $m-y<R$ and $|I|=s\le R$, hence $a-y\le2R$ for $a\in I$; similarly, $a-y\le2r$ for $a\in J$. By Lemma \ref{lem:cells}(1) we thus obtain
		\[ 0\le\rho(y)\le2R\mu(I)+2r\mu(J)\le\frac{2N}s+\frac{2N}t\le\frac{4N}t. \]
		
		\medskip\noindent\emph{Integration by parts.} We now exploit the oscillation by means of an integration by parts. The standard approach would be to divide by $\psi'$, but this function may vanish, and one would also need to estimate its variation. We instead replace $\sigma\psi'$ with a more regular function $p$, to be determined in a moment: if $p$ is smooth and positive on $Y$, then $(\e^{2\pi\ii\psi})'=2\pi\ii\psi'\e^{2\pi\ii\psi}$ implies
		\[ \int_Y\e^{2\pi\ii\psi}\phi\dd y=\frac\sigma{2\pi\ii}\int_Y\frac\phi p\,(\e^{2\pi\ii\psi})'\dd y+\int_Y\e^{2\pi\ii\psi}\,\frac\phi p\,(p-\sigma\psi')\dd y. \]
		We integrate by parts in the first term, which is under control if $\phi/p$ is monotone, while the second one is an error that is small if $p$ is close to $\sigma\psi'$. The natural candidate for $p$ is the contribution of the gap, which is affine and differs from $\sigma\psi'$ by $\rho$; since it may be smaller than $\rho$ (it actually vanishes if $I=J$), we add to it a constant of the same size as the error, namely we set
		\[ p(y)\coloneqq\frac Nt+\int_G(a-y)\dd\mu(a),\qquad\text{so that}\qquad|p(y)-\sigma\psi'(y)|=\Big|\frac Nt-\rho(y)\Big|\le\frac{4N}t. \]
		Since $\mu$ is a positive measure we infer that $p$ is positive and nonincreasing on $Y$, hence $\phi/p$ is positive and increasing, as desired. As a result, if $y_0<y_1$ denote the endpoints of $Y$ (if $Y$ is empty or a singleton there is nothing to prove), then integrating by parts we obtain
		\begin{align*}
			\Big|\int_Y\frac\phi p\,(\e^{2\pi\ii\psi})'\dd y\Big|&=\bigg|\Big[\frac\phi p\,\e^{2\pi\ii\psi}\Big]_{y_0}^{y_1}-\int_Y\Big(\frac\phi p\Big)'\e^{2\pi\ii\psi}\dd y\bigg|\\
			&\le\Big(\frac\phi p\Big)(y_1)+\Big(\frac\phi p\Big)(y_0)+\int_Y\Big(\frac\phi p\Big)'\dd y=2\Big(\frac\phi p\Big)(y_1)=2\sup_Y\frac\phi p,
		\end{align*}
		while for the error term we have
		\[ \Big|\int_Y\e^{2\pi\ii\psi}\,\frac\phi p\,(p-\sigma\psi')\dd y\Big|\le|Y|\cdot\frac{4N}t\sup_Y\frac\phi p\le8N\sup_Y\frac\phi p. \]
		Finally, since $a-y\ge r/2=Nt/2$ for $a\in G$, we have
		\[ p(y)\ge\frac Nt\Big(1+\frac{t^2\mu(G)}2\Big), \]
		and after recalling that $N\ge1$ and $\phi\le(Rr)^{-1}$ we conclude that
		\[ |K_{IJ}(x,z)|\lesssim N\sup_Y\frac\phi p\lesssim N\cdot\frac1{Rr}\cdot\frac tN\cdot\frac1{1+t^2\mu(G)}=\frac1{N^2s}\cdot\frac1{1+t^2\mu(G)}. \qedhere \]
	\end{proof}
	
	\subsection{Summation over the stopping partition}\label{sec:summation}
	
	It remains now to sum the pair estimates, and we do so by means of Schur's test.
	
	Let us first consider only cells of a given length $s$, and set $R=Ns$. Lemma \ref{lem:pair} implies that a point $x$ is involved only with the $O(N)$ cells $I$ such that $x\in I+[R/2,R]$; each of them interacts with $O(N)$ cells $J$, and $z$ ranges over an interval of length $O(s)$ for each pair. If we control only the size of the kernels, then we can just conclude that the integral in $z$ of the modulus of the kernel of $T_N^+(T_N^+)^*$ is $O(N\cdot N\cdot s/(N^2s))=O(1)$, with no decay in $N$, in accordance with Remark \ref{rem:entropy}. On the other hand, by Lemma \ref{lem:cells}(3) the factor $(1+t^2\mu(G))^{-1}$ in \eqref{eq:pair} (here with $t=s$) is $O(1/\ell)$ for the $\ell$-th closest cell $J$ on each side of $I$; the sum over $J$ is then $O(\log(2N))$ instead of $O(N)$, and the integral becomes $O(N^{-1}\log(2N))$.
	
	In the general situation, however, the same $x$ may belong to the windows $I+[R/2,R]$ of cells of arbitrarily many different lengths, and in particular the number of cells $I$ involved is no longer $O(N)$. It is convenient to group the cells according to their length: for $N$ fixed and $s\in2^{\mathbb Z}$, set
	\[ T_{N,s}\coloneqq\sum_{|I|=s}V_I,\qquad T_N^+=\sum_sT_{N,s}, \]
	where $I$ ranges over the cells of the given finite family. We now show that the operators $T_{N,s}$ are almost orthogonal, with decay both in $N$ and in the ratio of the lengths.
	
	\begin{lemma}[Almost orthogonality]\label{lem:orth}
		Given $s,t\in2^{\mathbb Z}$, set $q\coloneqq\max\{s/t,t/s\}$. Then
		\[ \max\big\{\norm{T_{N,s}T_{N,t}^*}_{L^2\to L^2},\norm{T_{N,s}^*T_{N,t}}_{L^2\to L^2}\big\}\lesssim(Nq)^{-1/8}. \]
	\end{lemma}
	
	\begin{proof}
		Taking adjoints shows that it is not restrictive to assume $s\ge t$, hence $q=s/t$. Set then $R\coloneqq Ns$ and $r\coloneqq Nt$, and let $K=\sum_{I,J}K_{IJ}$ be the kernel of $T_{N,s}T_{N,t}^*$ with $|I|=s$ and $|J|=t$. The goal is to apply Schur's test to $K$: the integral in $z$ provides the decay, while a uniform bound is enough for the integral in $x$.
		
		\medskip\noindent\emph{Integration in $z$.} Fix $x\in\R$; in view of Lemma \ref{lem:pair} we have $K_{IJ}(x,\cdot)=0$ unless $x\in I+[R/2,R]$, that is, unless $I$ meets the interval $[x-R,x-R/2]$. Since the latter has length $Ns/2$ and the cells are disjoint, there are $O(N)$ cells $I$ of length $s$ with this property. Let us fix one of them and note that the cells $J$ of length $t$ with $V_IV_J^*\ne0$ lie within distance $R$ of $I$, hence they are contained in an interval of length $O(R)$ and there are $O(R/t)=O(Nq)$ of them. Let then $J_1,J_2,\ldots$ be those lying on a given side of $I$, ordered by increasing distance from $I$; the gap $G_\ell$ between $I$ and $J_\ell$ contains $J_1,\ldots,J_{\ell-1}$, therefore $1+t^2\mu(G_\ell)\ge\ell/36$ by Lemma \ref{lem:cells}(3) with $k\ge\ell-1$. Summing over $\ell$ on both sides of $I$, and adding the term with $J=I$ if $s=t$ (which equals $1$, since $G=\varnothing$), yield
		\[ \sum_{J:\,V_IV_J^*\ne0}\frac1{1+t^2\mu(G)}\le1+2\sum_{1\le\ell\lesssim Nq}\frac{36}\ell\lesssim\log(2Nq). \]
		Finally, for each $J$ the variable $z$ is confined both to $J+[r/2,r]$, which has length $O(r)$, and to the interval determined by $(x-z)/2\in I-J$, which has length $O(s)$; the function $K_{IJ}(x,\cdot)$ is then supported in a set of measure $O(\min\{r,s\})$, hence $O(\sqrt{rs})$. Summing then \eqref{eq:pair} over $I$ and $J$ gives
		\[ \int_\R|K(x,z)|\dd z\lesssim N\cdot\frac{\sqrt{rs}}{N^2s}\log(2Nq)=\frac{\log(2Nq)}{\sqrt{Nq}}\lesssim(Nq)^{-1/4}. \]
		
		\medskip\noindent\emph{Integration in $x$.} Here the size of the kernels is enough: since each midpoint belongs to a single cell, for every $(x,y)$ at most one of the terms $V_I(x,y)$ with $|I|=s$ does not vanish, hence the kernel of $T_{N,s}$ satisfies
		\[ |T_{N,s}(x,y)|\le\frac1{2\pi R}\one_{[R,2R)}(x-y), \]
		and the integral of the right-hand side, either in $x$ or in $y$, equals $\frac1{2\pi}$. The same holds for $T_{N,t}$ with $r$ in place of $R$. As a result, integrating first in $x$ and then in $y$ we obtain, for every $z\in\R$,
		\[ \int_\R|K(x,z)|\dd x\le\int_\R\Big(\int_\R|T_{N,s}(x,y)|\dd x\Big)|T_{N,t}(z,y)|\dd y\le\frac1{4\pi^2}. \]
		
		\medskip\noindent\emph{Conclusion.} Combining the two bounds, Schur's test finally gives
		\[ \norm{T_{N,s}T_{N,t}^*}_{L^2\to L^2}\le\Big(\sup_{x\in\R}\int_\R|K(x,z)|\dd z\Big)^{1/2}\Big(\sup_{z\in\R}\int_\R|K(x,z)|\dd x\Big)^{1/2}\lesssim(Nq)^{-1/8}. \]
		For the other product we easily reduce to the previous case by reflection: consider the convex function $\check\gamma(u)\coloneqq\gamma(-u)$, whose cells are the reflections of those of $\gamma$ (up to endpoints) and let $\check T_{N,s}$ be the corresponding operators, associated with the reflected family of cells. It follows from \eqref{eq:VI} that the kernel of $T_{N,s}^*$ at $(-x,-y)$ is the complex conjugate of that of $\check T_{N,s}$ at $(x,y)$, and the same relation then holds between $T_{N,s}^*T_{N,t}$ and $\check T_{N,s}\check T_{N,t}^*$. Consequently, these products have the same norm and the previous argument applies to $\check\gamma$.
	\end{proof}
	
	\begin{proof}[Proof of Proposition \ref{prop:decay}]
		For fixed $s$ there are at most two lengths $t$ with $q=2^j$, for every $j\ge0$. Combining the Cotlar-Stein lemma \cite[Chapter VII]{Stein} with Lemma \ref{lem:orth} yields
		\[ \norm{T_N^+}_{L^2\to L^2}\lesssim\sum_{j\ge0}(2^jN)^{-1/16}\lesssim N^{-1/16}. \qedhere \]
	\end{proof}
	
	\subsection{Extension to \texorpdfstring{$L^p$}{Lp}}\label{sec:lp}
	
	Finally, we show that the previous results extend to $L^p(\R)$ for every $1<p<\infty$ (the endpoints $p=1$ and $p=\infty$ must be excluded, already for the half-plane $\{\xi>0\}$). Taming oscillations is actually needed only on $L^2(\R)$, whereas for the other exponents we combine Proposition \ref{prop:decay} with a bound without decay for the modulus of the kernels.
	
	\begin{corollary}[Bounds on $L^p$]\label{cor:lp}
		Fix $1<p<\infty$ and let $p'$ be the conjugate exponent. There is a constant $C_p>0$, depending only on $p$, such that:
		\begin{enumerate}
			\item $\norm{T_\gamma^\epsilon}_{L^p\to L^p}\le C_p$ for every convex or concave function $\gamma\colon\R\to\R$ and all $\epsilon>0$.
			\item $|\IE(f,g)|\le C_p\norm{f}_{L^p}\norm{g}_{L^{p'}}$ for every convex set $E\subset\R^2$ and all $f,g\in\mathcal S(\R)$.
			\item If $a$ is as in Corollary \ref{cor:weight}, then $\Op(a)$ extends to a bounded operator on $L^p(\R)$, with $\norm{\Op(a)}_{L^p\to L^p}\le C_p\norm{a}_{L^\infty}$.
		\end{enumerate}
	\end{corollary}
	
	\begin{proof}
		The bound for $T_0$ is provided by Lemma \ref{lem:short}. Moreover, the reductions at the beginning of Section \ref{sec:plane} still apply on $L^p(\R)$: for affine $\gamma$ the operator $T_\gamma^\epsilon$ is conjugated by unimodular functions to a multiple of a truncated Hilbert transform, and the bound for $\mathsf H_*$ suffices.
		
		\medskip\noindent\emph{Long separations.} Setting $x=m+u$ and $y=m-u$ in \eqref{eq:VI}, and since every midpoint belongs to a single cell, for every $N$ we have
		\[ |\langle T_N^+f,g\rangle|\lesssim\int_\R\sup_{r>0}\frac1{2r}\int_{-r}^r|f(m-u)g(m+u)|\dd u\dd m\lesssim_p\norm{f}_{L^p}\norm{g}_{L^{p'}}, \]
		where we used Lacey's theorem on the bilinear maximal function \cite{LaceyMax}. This bound without decay holds for every exponent in $(1,\infty)$; if in particular $p\ne2$, we fix an exponent $q=q(p)$ such that $p$ lies strictly between $2$ and $q$, and interpolate between the bound on $L^q(\R)$ and Proposition \ref{prop:decay}; we thus obtain $\norm{T_N^+}_{L^p\to L^p}\lesssim_pN^{-\theta}$ for some $\theta=\theta(p)>0$. The same holds for the adjoint operators by duality, since $p$ is arbitrary, hence we can sum over $N$ as in Section \ref{sec:split}, proving (1).
		
		\medskip\noindent\emph{Convex sets and symbols.} By (1) and Proposition \ref{prop:subgraph} we have $|\langle T_\gamma f,g\rangle|\le C_p\norm{f}_{L^p}\norm{g}_{L^{p'}}$ for all $f,g\in\mathcal S(\R)$. The claims (2) and (3) then follow (up to enlarging $C_p$) as in the proofs of Theorem \ref{thm:plane} and Corollary \ref{cor:weight}, with H\"older's inequality in place of the Cauchy-Schwarz inequality.
	\end{proof}
	
	\begin{unremark}[Convergence of the truncations]
		Let $\gamma$ be convex or concave and fix $1<p<\infty$; $T_\gamma$ extends to a bounded operator on $L^p(\R)$ in light of Corollary \ref{cor:lp} and Proposition \ref{prop:subgraph}. Moreover, for every $f\in L^p(\R)$ we have
		\[ T_\gamma^\epsilon f\longrightarrow T_\gamma f\qquad\text{in }L^p(\R)\text{ and almost everywhere as }\epsilon\downarrow0. \]
		To prove this claim, it is enough to compare $T_\gamma^\epsilon$ with the truncated Hilbert transform, for which both types of convergence hold \cite[Theorem 5.1.12]{GrafakosCFA}. The part of $T_\gamma^\epsilon f$ with $|x-y|\ge1$ converges absolutely by H\"older's inequality and does not depend on $\epsilon<1$; on the other hand, for $|x-y|<1$ we isolate the Hilbert kernel by writing
		\[ \frac{\e^{2\pi\ii(x-y)\gamma(m)}}{2\pi\ii(x-y)}=\frac1{2\pi\ii(x-y)}+\frac{\e^{2\pi\ii(x-y)\gamma(m)}-1}{2\pi\ii(x-y)}, \]
		where the modulus of the last term is at most $|\gamma(m)|$, since $|\e^{\ii\theta}-1|\le|\theta|$ for $\theta\in\R$. As $\gamma$ is locally bounded, dominated convergence implies that the contribution of this term converges for every $x$, and almost everywhere convergence follows.
		
		Convergence in $L^p$ follows by a standard density argument combined with Corollary \ref{cor:lp}, since when $f$ is bounded with compact support, the same contribution is bounded and supported in a fixed bounded set, uniformly in $\epsilon$. Finally, Proposition \ref{prop:subgraph} shows that the limit in $L^p(\R)$ is $T_\gamma f$, and it coincides with the almost everywhere limit along a subsequence.
	\end{unremark}
	
	\section{Final comments}\label{sec:questions}
	
	\subsection*{Size of the constant.} The optimal value of $C_0$ in \eqref{eq:plane} exceeds $1$ by \cite{DDL}, and we have not tried to optimize the constant provided by our proof. It would be of interest to know whether $\sup_E\norm{\Acal_E}_{L^2\to L^2}$ is close to the values computed for quarter planes in \cite{DDL,Lerner,WB}; see also \cite{Werner} for earlier work on wedges.
	
	\subsection*{Modulated singular integrals.} Setting $m=(x+y)/2$ and $t=x-y$ in \eqref{eq:T}, for $f,g\in\mathcal S(\R)$ we have
	\[ \langle T_\gamma f,g\rangle=\frac1{2\pi\ii}\int_\R\bigg(\operatorname{p.v.}\int_\R f(m-t/2)\overline{g(m+t/2)}\e^{2\pi\ii t\gamma(m)}\,\frac1t\dd t\bigg)\dd m. \]
	The inner integral is a bilinear Hilbert transform modulated at the frequency $\gamma(m)$. In particular, if $\gamma$ is an arbitrary measurable function this coincides with a linearization of the maximally modulated operator of \cite[Remark 10.6]{BGNO}, which in turn corresponds to the resonant exponent $a=1$ in the family of modulations $\e^{\ii\lambda t^a}$ considered in \cite{BBLV}, which is excluded from the boundedness theorem proved there. Proposition \ref{prop:graph} does not bound this operator, for two reasons: it only controls the integral in $m$, not that of the modulus of the inner integral, and it requires $\gamma$ to be convex or concave. It is unclear to us which wider classes of modulations can be treated by means of a stopping partition: for a difference of convex functions $\mu$ is no longer positive, and the contributions to \eqref{eq:identity} may cancel each other even if the total variation of $\mu$ in the gap is large.
	
	\subsection*{Integrability.} By Theorem \ref{thm:plane}, $\langle\Acal_Ef,g\rangle$ is well defined for every convex set $E$ and all $f,g\in L^2(\R)$. If $|E|=\infty$, however, it is not clear in which sense it coincides with the integral of $W(f,g)$ over $E$. This is always true in the limit along convex exhaustions: if $E_j$ are convex sets of finite measure such that $\one_{E_j}\to\one_E$ almost everywhere (for instance, $E_j=E\cap[-j,j]^2$), then
	\[ \lim_{j\to\infty}\int_{E_j}W(f,g)(z)\dd z=\langle\Acal_Ef,g\rangle,\qquad f,g\in L^2(\R). \]
	Indeed, for $f,g\in\mathcal S(\R)$ this follows by dominated convergence, and the general case follows by density, since the operators $\Acal_{E_j}$ are uniformly bounded by Theorem \ref{thm:plane}. On the other hand, the integral over $E$ need not converge absolutely: if $f=\one_{[-1/2,1/2]}$ then
	\[ Wf(x,\xi)=\frac{\sin(2\pi(1-2|x|)\xi)}{\pi\xi},\qquad|x|<\frac12, \]
	hence both the positive and the negative parts of $Wf$ have infinite integral over the half-plane $\{\xi>0\}$. In this connection, we mention that Lerner \cite{LernerCones} exhibits cones of $\R^{2d}$ (with $d\ge2$) on which the integral of the Wigner distribution of suitable $L^2$ functions does not converge.
	
	\subsection*{Weighted estimates for the Schr\"odinger equation.} The free Schr\"odinger evolution of $f\in\mathcal S(\R)$ is given by $u(x,t)\coloneqq\int_\R\e^{2\pi\ii(x\xi+t\xi^2)}\hat f(\xi)\dd\xi$; consider now a weight $w\ge0$ on $\R^2$ with ray transform $\rho^*w(x,v)\coloneqq\int_\R w(x-2tv,t)\dd t$, and assume that $\rho^*w\in L^\infty(\R^2)$. Since $W(u(\cdot,t))(x,v)=Wf(x+2tv,v)$, the identity $\int_\R W(u(\cdot,t))(x,v)\dd v=|u(x,t)|^2$ combined with Fubini's theorem (note that $\int_{\R^2}|Wf|\rho^*w<\infty$) gives
	\[ \int_{\R^2}|u(x,t)|^2w(x,t)\dd x\dd t=\langle\Op(\rho^*w)f,f\rangle. \]
	A bound for $\Op(\rho^*w)$ in terms of $\norm{\rho^*w}_{L^\infty}$ is therefore an estimate of Mizohata-Takeuchi type, a remarkable connection with Flandrin's conjecture observed in \cite[Section 10]{BGNO}.
	
	In the case where the superlevel sets of $\rho^*w$ are convex, Corollary \ref{cor:weight} bounds this integral by $C_0\norm{\rho^*w}_{L^\infty}\norm{f}_{L^2}^2$. Unfortunately, this never happens if $w\in L^1(\R^2)$ has positive mass (in particular, if $w\ne0$ has compact support, since $\rho^*w$ is bounded). Indeed, choose two times $t_1<t_2$ near which $w$ has positive mass; as $v\to+\infty$ the corresponding portions of $\rho^*w(\cdot,\pm v)$ spread over intervals of length $O(v)$, hence there is a constant $c_w>0$, depending on $w$, such that $\rho^*w\ge c_w/v$ at some points $(x_+,v)$ and $(x_-,-v)$ with $x_+\approx2vt_2$ and $x_-\approx-2vt_1$. Now, fix $x_0$ such that $\rho^*w(x_0,0)>0$; if the superlevel sets were convex the same bound would hold at the midpoint $(x_v,0)$ of these points, where $x_v\approx v(t_2-t_1)$, and thus on the whole segment between $(x_0,0)$ and $(x_v,0)$ for $v$ large enough. The integral of $\rho^*w(\cdot,0)$ over $[x_v/2,x_v]$ would then be bounded from below by a positive constant independent of $v$, contradicting its integrability.
	
	Additional ideas are thus needed for localized weights, for which the Mizohata-Takeuchi conjecture is now known to fail in general \cite{Cairo,CFKOZZ,CZ}.
	
	\subsection*{Higher dimension.} The weak form of Flandrin's conjecture makes sense in $\R^{2d}$ for every $d\ge1$, but our argument is inherently tied to the case $d=1$. Indeed, for $d\ge2$ the section of a convex set over a midpoint $m\in\R^d$ is a convex subset of $\R^d$ rather than an interval, hence the integral in the frequency variable cannot be reduced to the contribution of two endpoints, and in turn to two graph operators. Moreover, the midpoints are no longer ordered, and there is no immediate analogue of the curvature mass in the gap between two cells.
	
\begin{figure}[htbp]
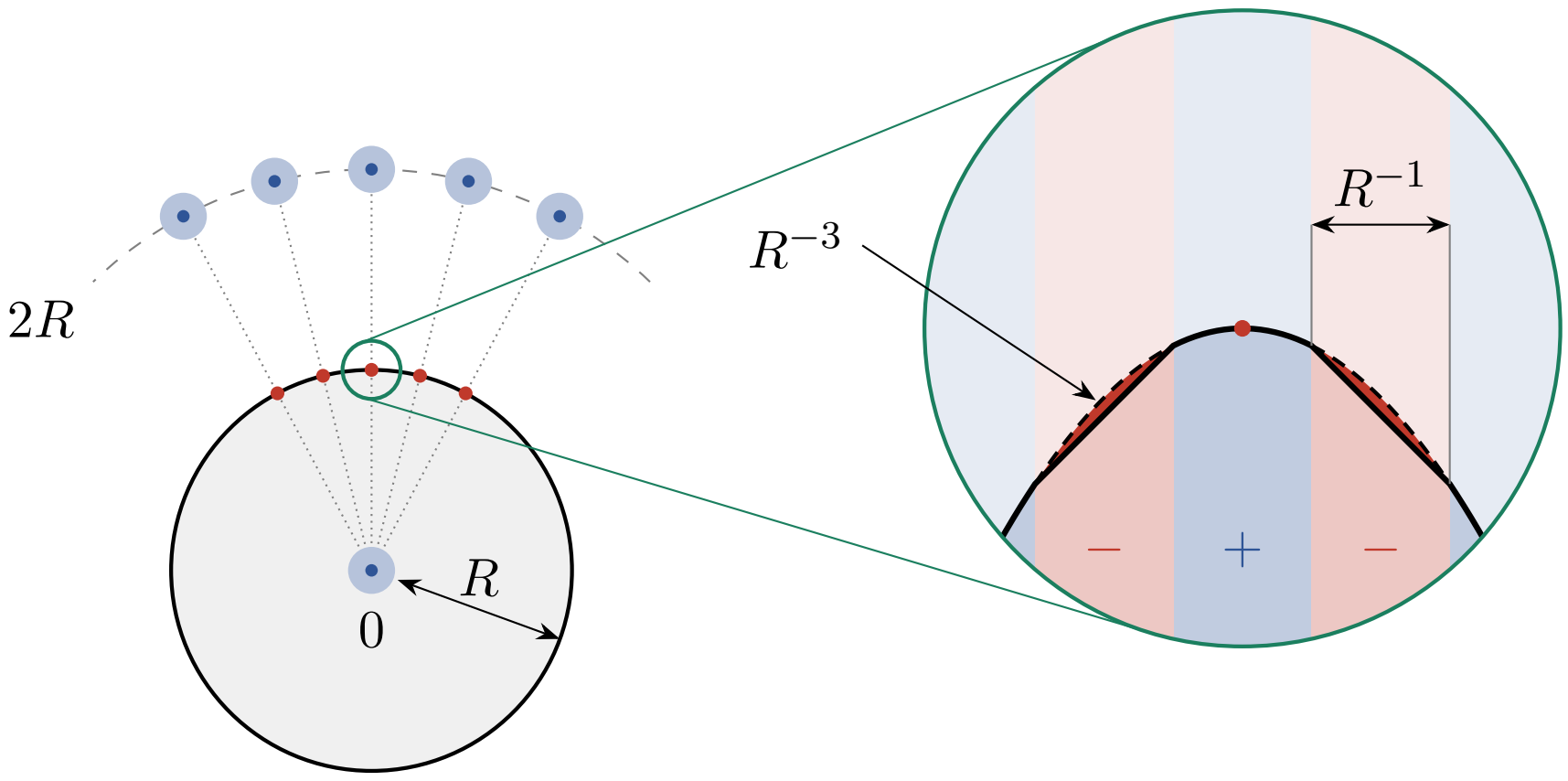

		\centering
		\includestandalone{figures/fig_interference}
		\caption{\label{fig:interference}The heuristic construction in higher dimension (not to scale). Left: a Gaussian centered at the origin and coherent states on the sphere of radius $2R$ (blue) interfere near the midpoints of their centers (red). Right: near each midpoint the interference oscillates at the scale $R^{-1}$ along the boundary of the ball; where it is negative, convexity allows for dents of depth of order $R^{-3}$ (dark red).}
	\end{figure}

	In addition, a different phenomenon suggests that the conjecture fails if the dimension is large enough. Recall from \cite[Lemma 2.1 and Theorem 3.1]{SST} that two distant coherent states interfere near the midpoint of their centers, with an amplitude that does not decrease as their separation grows, but with increasingly fast oscillations. Given $R\gg1$, let us then consider a Gaussian centered at the origin of $\R^{2d}$ and a normalized superposition of $M\asymp R^{2d-1}$ coherent states, whose centers form a maximal separated set, at a large but fixed scale, on a cap of the sphere of radius $2R$. The interference of the Gaussian with each of them has amplitude of order $M^{-1/2}$; it is localized at unit scale near a point of the boundary of the ball of radius $R$, where it oscillates at the scale $R^{-1}$ along a tangent direction. The corresponding integral over the ball is negligible due to the oscillation, but we may carve small dents in the boundary in order to remove the regions where the interference is negative (Figure \ref{fig:interference}). Since the boundary has curvature $R^{-1}$, convexity allows for dents of width $R^{-1}$ and depth of order $R^{-3}$. Near each of the $M$ midpoints there are about $R$ such dents, of unit length in the other directions, which remove a volume of order $R\cdot R^{-1}\cdot R^{-3}=R^{-3}$; hence the expected gain in the Wigner integral is
	\[ M\cdot M^{-1/2}\cdot R^{-3}\asymp R^{d-7/2}, \]
	which is unbounded as $R\to\infty$ if $d\ge4$ (while being negligible for $d=1$, in accordance with Theorem \ref{thm:plane}). A rigorous proof of this heuristic mechanism requires entirely different arguments, and would in any case leave open the low-dimensional scenarios $d=2,3$. A comprehensive analysis of the problem is thus deferred to a separate forthcoming paper.
	
	\newpage
	
	\section*{Statements and declarations}
	
	\noindent\textbf{Use of AI tools.} This paper concludes a longstanding project that I started years ago after reading \cite{DDL} and \cite{Lerner}, and to which I periodically returned with different attacks, also relying on the experience gained in related works \cite{NRT,NT,SST,SSTBJ,SvelaTrapasso}. In the summer of 2026 I resumed active work on the problem with the help of AI systems (ChatGPT and Claude), motivated by the techniques used in the recent work \cite{GT}; these tools helped me organize the previous efforts into a coherent framework and explore new directions. The main ingredients (the cubic scale, the decomposition of the midpoint line, the role of the curvature between distant pieces) had long been in place, but they were tied to a single global scale; despite progressive refinements, the resulting bounds still contained logarithmic terms or were uniform only for special classes of convex sets. The key missing piece was a local arrangement of these ingredients: a first version of it, essentially amounting to the stopping partition developed in Section \ref{sec:partition}, was proposed by GPT-6.3 Astra in ChatGPT in December 2026; this allowed me to quickly overcome all the remaining obstructions, and even to go further with the extension to $L^p$. As for the higher-dimensional construction outlined in Section \ref{sec:questions}, ultimately inspired by the interference effects discussed in \cite{SST}, I have preferred to share the basic idea already here and to reserve time for its careful distillation.
	
	More generally, the same AI tools were used to explore and discuss mathematical ideas, turn heuristics into precise arguments, check calculations and proofs, trace prior literature, draft and revise parts of the text, and prepare the figures. I have validated and reworked all the AI-assisted material, and I take full responsibility for the content of the manuscript.
	
	\noindent\textbf{Competing interests.} The author declares that there is no conflict of interest.
	
	\noindent\textbf{Data availability.} No external datasets were generated or analyzed during this research.

\end{document}